\documentclass[reqno]{amsart}

\usepackage[title]{appendix}
\usepackage[french,english]{babel}
\usepackage[utf8]{inputenc}
\usepackage[T1]{fontenc}
\usepackage{comment}
\usepackage{palatino}
\usepackage[autostyle]{csquotes}
\usepackage{amsmath}
\usepackage{amsfonts,amssymb,amsmath,latexsym,mathrsfs,bbm,stmaryrd}
\usepackage[all]{xy}
\usepackage[usenames]{color}
\usepackage{epsfig}
\usepackage{graphicx}
\usepackage{subcaption}
\usepackage{float,enumerate}
\usepackage{amsthm}
\usepackage{thmtools}
\usepackage{thm-restate}
\usepackage[mathcal]{euscript}
\usepackage{times}
\usepackage{xcolor}
\usepackage[export]{adjustbox}
\usepackage{hyperref}

\theoremstyle{plain}
\newtheorem{theorem}{Theorem}[section]

\newtheorem{proposition}[theorem]{Proposition}

\newtheorem{lemma}[theorem]{Lemma}
\newtheorem{corollary}[theorem]{Corollary}

\theoremstyle{definition}
\newtheorem{definition}[theorem]{Definition}

\newtheorem{remark}[theorem]{Remark}

\numberwithin{equation}{section} 

\newtheorem{assumpy}{Assumption}
\newcounter{tmp}
\usepackage[T1]{fontenc}
\renewcommand{\P}{\mathbb{P}}

\def\C{{\mathbb C}}

\def\E{{\mathbb E}}

\def\N{{\mathbb N}}
\def\R{{\mathbb R}}

 \def\CA{{\mathcal A}}

\def\CF{{\mathcal F}}

\def\unit{{\bf 1}}

\def\d{{\rm d}}

\def\<{{\langle}}
\def\>{{\rangle}}

\DeclareMathOperator{\tr}{tr}
\DeclareMathOperator{\Tr}{tr}

\begin{document}
\hypersetup{hypertexnames=false}

\title[Matrix approximation of free SDEs]{Matrix approximation of free stochastic differential equations}
\author{Jiaxin Wei and Zhi Yin}
\address{School of Mathematics and Statistics, Central South University, Changsha, Hunan 410083, China}
\date{\today}

\begin{abstract}
We consider Hermitian matrix-valued stochastic differential equations and their free counterparts with locally Lipschitz real coefficient functions applied by functional calculus. The drift satisfies the condition $u\alpha(u)\le c_\alpha(1+u^2)$ for some $c_\alpha\ge0,$ and the square of the diffusion kernel has quadratic growth. We prove that the empirical spectral measure of the matrix-valued equation converges weakly to that of the corresponding free equation. Moreover, under local operator Lipschitz regularity and strongly convergent deterministic initial matrix, we prove almost-sure convergence of normalized polynomial traces and operator norms, uniformly over finite collections of observation times in a compact interval.
\end{abstract}
\maketitle

\section{Introduction}\label{sec:introduction}

The limiting behavior of high dimensional random matrices constitute one of the fundamental motivations for the development of free probability theory. For a normalized $N\times N$ random matrix 
drawn from the Gaussian unitary ensemble (GUE),
Wigner's semicircle law states that its empirical spectral
measure converges almost surely to the semicircular law
as $N\to\infty$ \cite{Wigner1955,MingoSpeicher2017}. Voiculescu extended this one-variable picture to the joint noncommutative distributions by establishing that independent random matrices in the ensembles considered in \cite{Voiculescu1991} are asymptotically free. These asymptotic freeness results followed Voiculescu's
foundational work on free probability theory
\cite{Voiculescu1985,Voiculescu1986}; see also
\cite{VoiculescuDykemaNica1992}.

The study of random matrix limits also extends to
matrix-valued stochastic processes. A basic example is normalized GUE Brownian motion, whose large-dimensional limit in noncommutative distribution is free Brownian motion \cite{biane1997,BianeCapitaineGuionnet2003}. 
Biane and Speicher \cite{BS1998} developed stochastic integration with respect to free Brownian motion and established free analogues of It\^o's formula, providing a framework for studying free stochastic differential equations. In their subsequent work \cite{BianeSpeicher2001}, they studied the multidimensional free diffusions for some class of drift $f,$ where the one-dimensional free diffusion has the form
\begin{equation}\notag
\d x_t=\d w_t-\frac12 f(x_t)\,\d t.
\end{equation}
Here $w$ is a free Brownian motion. They proved existence and uniqueness of solutions under suitable assumptions and introduced relative free entropy and relative free Fisher information for these processes. Along this line of research, a significant contribution was made by Guionnet and Shlyakhtenko \cite{GuionnetShlyakhtenko2009}, who studied multidimensional free diffusions associated with strictly convex noncommutative polynomial potentials $V$ where the derivative of $V$ equals to $f.$ Under suitable convexity assumptions, they proved the existence and uniqueness of stationary laws and established their connection with large-dimensional Hermitian random matrix models. 

Subsequently, Li, Li, and Xie \cite{li_law_2020} studied generalized Dyson Brownian motion with general external potentials. They proved that the associated empirical measure processes converge to solutions of nonlinear McKean-Vlasov equation. They also established a connection between the limiting dynamics and the gradient flow of Voiculescu's free entropy in Wasserstein space. Going beyond the diffusion case, Kemp \cite{Kemp2016} established the convergence in noncommutative distribution of Brownian motions on the general linear group $\mathbb{GL}_{N}$ to the corresponding free It\^{o} processes as $N \to \infty.$ More recently, Małecki and Pérez \cite{MP2022} investigated the asymptotic behavior of empirical spectral measures for general matrix-valued stochastic processes and characterized their subsequential limits. 
% \par}

Inspired by the above-mentioned research, we consider matrix-valued (and free) stochastic differential equations with more general drift and diffusion coefficients, and prove convergence of the matrix model to its free counterpart in both the weak and strong senses. It is a subsequent work of our previous paper \cite{WeiYin}, where we treated the well-posedness of free stochastic differential equations under a Lyapunov condition and studied stationary distributions. Another motivation comes from numerical analysis: since analytical solutions are usually difficult to obtain, numerical methods can help reveal properties of solutions  \cite{schluechtermannNumericalSolutionFree2022a, wei_stochastic_2025}, and the convergence of matrix-valued stochastic differential equations provides a theoretical foundation for implementing such methods.

\subsection{The matrix-valued and free stochastic differential equations}

For $N\ge1,$ let $\mathbb M_N$ be the algebra of complex $N\times N$ matrices, let $\mathbb M_N^{\mathrm{sa}}$ be its real vector space of Hermitian matrices, and write $\tr$ for the ordinary matrix trace and $N^{-1}\tr$ for the normalized trace. We use the operator norm $\|\cdot\|$ and the Hilbert-Schmidt norm $\|A\|_\mathrm{HS}:=(\tr(A^*A))^{1/2}.$ The symbols $I_N$ and $\unit_E$ denote the $N\times N$ identity matrix and the indicator of an event $E,$ respectively. 
% Throughout, we use the convention $\inf\varnothing=+\infty$.

Let $H_1,\ldots,H_{N^2}$ be an orthonormal basis of $\mathbb M_N^{\mathrm{sa}}$ for the real inner product $\tr(AB).$ A normalized GUE Brownian motion is
\begin{equation}\label{eq:W}
W_t^{(N)}=\frac1{\sqrt N}\sum_{d=1}^{N^2}H_dB_d(t),
\end{equation}
where $B_1,\ldots,B_{N^2}$ are independent standard real Brownian motions. Equivalently, the diagonal entries of $W_t^{(N)}$ are independent real Brownian motions of variance $t/N,$ and the upper-triangular off-diagonal entries are independent complex Brownian motions of total variance $t/N,$ subject to Hermitian symmetry. For $A\in\mathbb M_N,$ we have the following covariance identities:
\begin{equation}\label{eq:covariance}
\d (W_t^{(N)})_{ij}\d  (W_t^{(N)})_{kl}=\frac1N\delta_{il}\delta_{jk}\d t,\qquad \d W_t^{(N)}A\d W_t^{(N)}=\frac{1}{N}\tr(A)I_N\d t;
\end{equation}
see also \cite[Appendix A]{Nikitopoulos}. 

For each $N,$ let $X_0^{(N)}$ be an $\mathbb M_N^{\mathrm{sa}}$-valued random matrix. We consider the matrix-valued stochastic differential equation (SDE)
\begin{equation}\label{eq:matrix-SDE}
\d X_t^{(N)}=\alpha(X_t^{(N)})\d t+\sum_{i=1}^{\ell}\beta_i(X_t^{(N)})\d W_t^{(N)}\gamma_i(X_t^{(N)}),
\end{equation}
where the solution has the form
\begin{equation}\label{eq:matrix}
X_t^{(N)}=X_0^{(N)}+\int_0^t\alpha(X_s^{(N)})\d s+\sum_{i=1}^{\ell}\int_0^t\beta_i(X_s^{(N)})\d W_s^{(N)}\gamma_i(X_s^{(N)}).
\end{equation}
Here $\ell\ge1$ is fixed and the real functions $\alpha,\beta_i,\gamma_i$ are applied by functional calculus. Every summand is driven by the same Brownian motion. We define the diffusion kernel and its diagonal value as follows:
\begin{equation}\label{eq:kernel}
k(u,v)=\sum_{i=1}^{\ell}\beta_i(u)\gamma_i(v),\qquad \kappa(u)=k(u,u).
\end{equation}
We remark that all matrix processes are defined on a common probability space $(\Omega,\CF,\P),$ and $\E$ denotes expectation. The initial matrix $X_0^{(N)}$ is $\mathcal F_0^{(N)}$-measurable, and $\{W^{(N)}_t\}_{t\ge0}$ is a normalized GUE Brownian motion with respect to a complete right-continuous filtration $\{\mathcal F_t^{(N)}\}_{t\ge0}.$ 

Let $\lambda_1(X_t^{(N)}),\ldots,\lambda_N(X_t^{(N)})$ be the eigenvalues of $X_t^{(N)}$ given in \eqref{eq:matrix}. The empirical spectral measure is
\begin{equation}\label{eq:empirical-spectral-measure}
\mu_t^{(N)}=\frac1N\sum_{j=1}^N\delta_{\lambda_j(X_t^{(N)})},
\end{equation}
and the functional calculus gives
\begin{equation}\notag
\int_{\R}f(u)\mu_t^{(N)}(\d u)=\frac{1}{N}\tr f(X_t^{(N)})
\end{equation}
for every bounded continuous function $f.$

Let $(\CA,\tau)$ be a noncommutative probability space, where
$\CA$ is a von Neumann algebra and $\tau$ is a faithful normal
tracial state. Let $\{\CA_t\}_{t\ge0}$ be a filtration of $\CA$
by von Neumann subalgebras. A free Brownian motion $w$ is an adapted self-adjoint process such that $w_0=0$ and $w_t-w_s$ is semicircular of variance $t-s$ and free from $\CA_s$ whenever $s<t.$ 
Write $\CA^{\mathrm{sa}}:=\{a\in\CA:a=a^*\}.$ Let $x_0\in\CA_0^{\mathrm{sa}},$ the solution of free SDE corresponding to \eqref{eq:matrix} is
\begin{equation}\label{eq:free}
x_t=x_0+\int_0^t\alpha(x_s)\d s+\sum_{i=1}^{\ell}\int_0^t\beta_i(x_s)\d w_s\gamma_i(x_s).
\end{equation}
We use the free stochastic integral introduced by Biane and Speicher \cite{BS1998}. For a self-adjoint solution $x_t,$ the spectral measure $\mu_{x_t}$ is the unique probability measure on $\R$ satisfying
\begin{equation}\notag
\tau(f(x_t))=\int_{\R}f(u)\mu_{x_t}(\d u)
\end{equation}
for every bounded continuous function $f.$ In this paper, we will compare $\mu_t^{(N)}$ with $\mu_{x_t}$ and, under stronger assumptions, to compare the joint noncommutative distributions and operator norms of the processes $X^{(N)}$ and $x.$

\subsection{Coefficient assumptions and well-posedness}

The following coefficient assumptions are used in the statements below.

\medskip\noindent
{\renewcommand{\thetmp}{A-1}\refstepcounter{tmp}\label{ass:A1}%
\textbf{Assumption \thetmp.}} The real-valued functions $\alpha,\beta_i,\gamma_i$ are locally Lipschitz on $\R.$

\medskip\noindent
{\renewcommand{\thetmp}{A-2}\refstepcounter{tmp}\label{ass:A2}%
\textbf{Assumption \thetmp.}} For all $u,v\in\R,$
\begin{equation}\label{eq:symmetry-growth}
k(u,v)=k(v,u),\qquad 0\le k(u,v)^2\le K(1+u^2+v^2),
\end{equation}
where $K\ge0$ is independent of $u,$ $v,$ and $N.$
\vspace{1mm}

\begin{remark}
In this paper, we restrict ourselves to self-adjoint solutions of the free SDE \eqref{eq:free} and Hermitian solutions of the matrix-valued SDE \eqref{eq:matrix}. In fact, the symmetry in \eqref{eq:symmetry-growth} ensures that the diffusion term is self-adjoint when evaluated along a self-adjoint process. Indeed, for a self-adjoint operator $A$ and a bounded operator $H,$ denote $T_A(H):=\sum_{i=1}^{\ell}\beta_i(A)H\gamma_i(A).$ 
Since the coefficients are real-valued, for $H=H^*$ we obtain
\begin{equation}\label{eq:diffusion-self-adjoint}
T_A(H)^*=\sum_{i=1}^{\ell}\gamma_i(A)H\beta_i(A)=T_A(H).
\end{equation}
Together with the real-valued drift term and self-adjoint initial value, \eqref{eq:diffusion-self-adjoint} ensures that both the free SDE \eqref{eq:free} and the matrix-valued SDE \eqref{eq:matrix} preserve self-adjointness. We use this fact throughout without further mention.
\end{remark}

\begin{remark}\label{rmk:diffusion-condition}
Under the symmetry condition, the bounds
\begin{equation}\notag
|\beta_i(u)\gamma_j(u)|\le L(1+|u|),\qquad 1\le i,j\le\ell,
\end{equation}
for some $L\ge0$ imply the bound condition in \eqref{eq:symmetry-growth}, because 
\begin{equation}\notag
\begin{split}
k(u,v)^2&=k(u,v)k(v,u)
\le\sum_{i,j=1}^{\ell}|\beta_i(u)\gamma_j(u)|\,|\gamma_i(v)\beta_j(v)|\\
&\le\ell^2L^2(1+|u|)(1+|v|)\le2\ell^2L^2(1+u^2+v^2).
\end{split}
\end{equation}
\end{remark}

\medskip\noindent
{\renewcommand{\thetmp}{A-3}\refstepcounter{tmp}\label{ass:A3}%
\textbf{Assumption \thetmp.}} There is $c_\alpha\ge0$ such that for all $u\in\R$
\begin{equation}\label{eq:radial}
u\alpha(u)\le c_\alpha(1+u^2).
\end{equation}

\begin{remark}\label{rmk:drift-condition}
Condition \eqref{eq:radial} is weaker than an absolute linear growth bound $|\alpha(u)|\le C(1+|u|)$ for some $C\ge0$, as used in \cite{MP2022} and in the sufficient condition for global existence in \cite[Corollary~1.13]{JKN2026}. For example, both $\alpha(u)=u-u^3$ and $\alpha(u)=-ue^{u^2}$ satisfy \eqref{eq:radial} for a suitable $c_\alpha\ge0,$ although they do not satisfy the linear growth condition. Moreover, condition \eqref{eq:radial} also does not assert that 
\begin{equation}\notag
(u-v)(\alpha(u)-\alpha(v))\le L|u-v|^2
\end{equation}
for some $L \in\R,$ as was required in Guionnet and Shlyakhtenko's work \cite{GuionnetShlyakhtenko2009}.
\end{remark}

\medskip\noindent
{\renewcommand{\thetmp}{A-4}\refstepcounter{tmp}\label{ass:A4}%
\textbf{Assumption \thetmp.}} The functions $\alpha,\beta_i,\gamma_i$ are locally operator Lipschitz \cite{AP2016}: for each $R<\infty$ and each such function $f\in \{\alpha, \beta_i, \gamma_i\},$ there is $L_{f,R}<\infty$ such that for all self-adjoint elements $A,B$ with $\|A\|,\|B\|\le R,$
\begin{equation}\label{eq:oplip}
\|f(A)-f(B)\|\le L_{f,R}\|A-B\|.
\end{equation}
It is clear that Assumption~\ref{ass:A4} implies Assumption~\ref{ass:A1}.

We first establish global well-posedness for the free SDE
\eqref{eq:free} and the matrix-valued SDE \eqref{eq:matrix} under Assumptions~\ref{ass:A1}--\ref{ass:A3}.

In 2001, Biane and Speicher proved existence and uniqueness for free diffusions under a local operator Lipschitz condition and an operator Lyapunov bound \cite[Theorem 3.1]{BianeSpeicher2001}. Gao extended this study to equations driven by free L\'evy processes \cite[Lemma 3.2]{gao2008}.
Capitaine and Donati-Martin established global existence and uniqueness for a class of free SDEs under local operator Lipschitz and linear growth assumptions \cite[Proposition A.1]{CapitaineDonatiMartin2005}.
For free SDE with general diffusion term, Kargin proved local existence and uniqueness under local operator
Lipschitz assumptions \cite[Theorem 3.1]{Kargin2011}.
In our previous work, we established global existence and uniqueness of solutions in the noncommutative $L^2$-space under local Lipschitz assumptions in the $L^2$-norm and a Lyapunov condition \cite[Theorem 1.4]{WeiYin}.
More recently, the result of Jekel, Kemp, and Nikitopoulos
\cite[Corollary 1.13]{JKN2026} yields maximal existence and
uniqueness for the free SDE~\eqref{eq:free} under Assumption~\ref{ass:A1}, together with a sufficient condition for global existence. We now state our global well-posedness result for the free SDE~\eqref{eq:free}.

\begin{theorem}\label{thm:intro-free-global}
Under Assumptions~\ref{ass:A1}--\ref{ass:A3}, the free SDE \eqref{eq:free} has a unique global self-adjoint solution. Moreover, for every $T<\infty,$
\begin{equation}\notag
\sup_{0\le t\le T}\|x_t\|<\infty.
\end{equation}
\end{theorem}

The well-posedness of the matrix-valued SDE~\eqref{eq:matrix} has been studied at the level of the eigenvalue. Graczyk and Ma\l{}ecki established the global existence and  uniqueness of the SDE for its eigenvalue and eigenvector under Lipschitz, suitable regularity, and noncollision conditions  \cite[Theorem 6 and Corollary 3]{GraczykMalecki2013}. Li, Li, and Xie proved global existence and uniqueness
for generalized Dyson particle systems under local monotonicity and one-sided conditions \cite[Theorem 1.1]{li_law_2020}. Here we work directly with the matrix-valued SDE~\eqref{eq:matrix}.  Under Assumptions~\ref{ass:A1}--\ref{ass:A3}, we combine classical SDE theory with the traced functional matrix It\^o formula to establish global strong well-posedness, without requiring distinct initial eigenvalues or excluding eigenvalue collisions. We also derive normalized-moment bounds uniform in $N$ under simple initial-moment assumptions. We state these conclusions in the following theorems.

For every integer $p\ge1,$ denote
\begin{equation}\label{eq:initial-weak}
U_p:=\sup_N\E\frac{1}{N}\tr|X_0^{(N)}|^{2p}.
\end{equation}
The quantity $U_p$ is allowed to be infinite unless a result explicitly assumes $U_p<\infty.$

\begin{theorem}\label{thm:intro-matrix-global}
Under Assumptions~\ref{ass:A1}--\ref{ass:A3}, the matrix-valued SDE \eqref{eq:matrix} has a unique global continuous Hermitian strong solution for each $N.$ For each integer $p\ge1,$ let $c_p=4pc_\alpha+3Kp(2p-1).$ If $U_p<\infty,$ then for every $T<\infty,$
\begin{equation}\label{eq:moment-uniform-bound}
  \sup_N\sup_{0\le t\le T}\E\frac1N\tr|X_t^{(N)}|^{2p}\le e^{c_pT}(1+U_p)-1.
\end{equation}
Moreover, for every $A>0,$
\begin{equation}\label{eq:maximal-moment}
\sup_N\P\left(\sup_{0\le t\le T}\frac1N\tr|X_t^{(N)}|^{2p}>A\right)\le\frac{e^{c_pT}(1+U_p)}{1+A}.
\end{equation}
\end{theorem}

The normalized-moment bounds concern averages of the eigenvalues and are used in the weak-convergence
argument in Section~\ref{sec:weak}.
The strong-convergence argument in Section~\ref{sec:strong}
also requires an operator-norm bound, which controls the
largest singular value.
The next theorem provides such a bound when the initial
operator norms are uniformly bounded.
\begin{theorem}\label{thm:matrix-uniform-bound}
Suppose that Assumptions~\ref{ass:A1}--\ref{ass:A3} hold and that $\|X_0^{(N)}\|\le B$ almost surely for every $N,$ for some deterministic $B<\infty.$ Then for every $T>0,$ there are constants $B_T<\infty$ and $c>0,$ independent of $N,$ such that
\begin{equation}\label{eq:matrix-uniform-tail}
\P\!\left(\sup_{0\le t\le T}\|X_t^{(N)}\|\ge B_T\right)\le e^{-cN}.
\end{equation}
Consequently, on one event of probability one,
\begin{equation}\label{eq:matrix-uniform-bound}
\sup_{N\ge1}\sup_{0\le t\le T}\|X_t^{(N)}\|<\infty.
\end{equation}
\end{theorem}

\begin{remark}
One may expect that the $p$-th moment bound \eqref{eq:maximal-moment} would imply the operator norm bound \eqref{eq:matrix-uniform-tail} via 
\begin{equation}\notag
\|X_t^{(N)}\| =\lim_{p \to \infty} \left(  \frac1N\tr|X_t^{(N)}|^{2p} \right)^{1/2p}. 
\end{equation}
However, this approach proved unsuccessful. By using the sphere-covering technique \cite{Vershynin2018}, we are able to prove Proposition \ref{prop:matrix-exp}, which ultimately implies \eqref{eq:matrix-uniform-tail}.

The uniform bound \eqref{eq:matrix-uniform-tail} for $\|X_t^{(N)}\|$ is also crucial in Guionnet-Shlyakhtenko's work \cite{GuionnetShlyakhtenko2009}. Based on the existence of the stable solution, they used the Brascamp-Lieb inequality \cite{Alice-2007} to overcome the above-mentioned obstacle; however, their approach is also not applicable in our case.
\end{remark}

%%%%%%%%%%%%%%%%%%%%%%%%%%%%%%%%%%%%%%%%%%%%
\subsection{Weak convergence}

Let $\mathcal P(\R)$ denote the Borel probability measures on $\R,$
equipped with the weak topology.
For $T<\infty,$ the space $C([0,T],\mathcal P(\R))$ consists of
weakly continuous $\mathcal P(\R)$-valued processes and is equipped
with the topology of uniform convergence with respect to a bounded
metric $d_{\mathrm w}$ inducing the weak topology. An explicit choice
of $d_{\mathrm w}$ will be specified below.
For stochastic processes in $C([0,T],\mathcal P(\R)),$ $\mu^{(n)}\Rightarrow\mu$ as $n\to\infty$ denotes
convergence in distribution, whereas
$\mu^{(n)}\xrightarrow{\P}\mu$ as $n\to\infty$ means
\begin{equation}\notag
\P\left(
\sup_{0\le t\le T}
d_{\mathrm w}(\mu_t^{(n)},\mu_t)>\varepsilon
\right)\longrightarrow0
\qquad\text{for every }\varepsilon>0.
\end{equation}
For the solution $X^{(N)}$ of the matrix-valued SDE
\eqref{eq:matrix}, we call 
$\mu^{(N)}=\{\mu_t^{(N)}\}_{0\le t\le T}$
the associated empirical measure process. For the solution $x$ of the free SDE \eqref{eq:free}, we call 
$\mu_x=\{\mu_{x_t}\}_{0\le t\le T}$
the associated spectral measure process.
In this paper, we say that the matrix-valued stochastic processes $X^{(N)}$ converges weakly to the free stochastic processes $x$ on the time interval $[0,T]$ if
$\mu^{(N)}\to\mu_{x}$ as $N\to\infty$
in $C([0,T],\mathcal P(\R)).$ The precise sense in which this convergence holds will be specified in the results below.

Weak convergence of matrix-valued stochastic processes has been established in several work.
 For generalized Dyson Brownian motion, Li, Li, and Xie proved tightness of the empirical measure processes  with general convex potential, identifying the limit through a nonlinear McKean--Vlasov equation \cite[Theorem 1.1]{li_law_2020}. Ma\l{}ecki and P\'erez proved tightness of empirical measure processes and characterized subsequential limits for a broad class of random-matrix flows \cite[Theorem 1]{MP2022}. 
Song, Yao, and Yuan obtained analogous empirical measure results for matrix-valued SDE driven by fractional Brownian motion \cite[Theorems 3.1--3.3]{SongYaoYuan}.

Our approach is to study the empirical measure processes directly
through their Cauchy transforms.
Let $\C^+=\{z\in\C:\operatorname{Im}z>0\}.$
For $\nu\in\mathcal P(\R),$ the Cauchy transform is given by
\begin{equation}\notag
G_z(\nu)
=
\int_\R\frac{1}{z-u}\nu(\d u),
\qquad z\in\C^+.
\end{equation}
The Cauchy transform uniquely determines the measures $\nu,$ and convergence of
Cauchy transforms characterizes weak convergence to the measures. More precisely, fix a countable dense subset
$\{z_j\}_{j\ge1}$ of $\C^+.$ The metric
\begin{equation}\label{eq:metric}
d_{\mathrm w}(\nu,\widetilde\nu)
=
\sum_{j\ge1}2^{-j}
\bigl(
|G_{z_j}(\nu)-G_{z_j}(\widetilde\nu)|\wedge1
\bigr)
\end{equation}
induces the weak topology on $\mathcal P(\R)$; see
\cite[Chapter 3, Theorems 6 and 13]{MingoSpeicher2017}.
Thus the Cauchy transforms provide a common framework for proving
tightness and identifying subsequential limits of the family of empirical measure processes.

By the definition of the empirical spectral measure
in \eqref{eq:empirical-spectral-measure}, we have 
\begin{equation}\notag
G_z(\mu_t^{(N)})
=
\frac1N\tr(zI_N-X_t^{(N)})^{-1}.
\end{equation}
Then, we first apply the traced functional matrix It\^o formula to the resolvent
yields an equation for $G_z(\mu_t^{(N)}),$ as stated in the following proposition.

\begin{proposition}\label{prop:intro-resolvent}
Suppose that Assumptions~\ref{ass:A1}--\ref{ass:A3} hold.
Then, for every $N\ge1,$ $t\ge0,$ and $z\in\C^+,$
\begin{equation}\label{eq:intro-resolvent-equation}
\begin{split}
G_z(\mu_t^{(N)})
={}&G_z(\mu_0^{(N)})
+\int_0^t\int_\R
\frac{\alpha(u)}{(z-u)^2}
\mu_s^{(N)}(\d u)\d s\\
&+\int_0^t\iint_{\R^2}
\frac{k(u,v)^2}{(z-u)^2(z-v)}
\mu_s^{(N)}(\d u)
\mu_s^{(N)}(\d v)\d s
+M_t^{(N)}(z),
\end{split}
\end{equation}
where 
\begin{equation}\label{eq:intro-resolvent-martingale}
M_t^{(N)}(z)
=
\frac1N\tr\int_0^t
\kappa(X_s^{(N)})
(zI_N-X_s^{(N)})^{-2}\d W_s^{(N)}.
\end{equation}
Moreover, for every $T<\infty$ and $z\in\C^+,$
\begin{equation}\notag
\sup_{0\le t\le T}|M_t^{(N)}(z)|
\longrightarrow0
\qquad\text{almost surely as }N\to\infty.
\end{equation}
\end{proposition}

To prove tightness of the family of  empirical measure processes, we
impose the following initial condition.
For $\nu\in\mathcal P(\R)$ and every $\nu$-integrable function $f,$
denote $\langle\nu,f\rangle:=\int_\R f(u)\nu(\d u)$ and
$m_r(\nu):=\langle\nu,|u|^r\rangle$ for $r\ge0.$

\medskip\noindent
{\renewcommand{\thetmp}{I-1}\refstepcounter{tmp}\label{ass:I1}%
\textbf{Assumption \thetmp.}}
We assume $U_1<\infty,$ with $U_1$ defined
in \eqref{eq:initial-weak}.

\begin{remark}\label{rmk:initial-condition-weak}
Assumption~\ref{ass:I1} only need the initial second-moment bound instead of the assumption in \cite{MP2022}, where the authors assumed $U_4< \infty.$
\end{remark}

We next use \eqref{eq:intro-resolvent-equation} to prove, for every
$z\in\C^+$ and $\varepsilon>0,$
\begin{equation}\notag
\lim_{\delta\downarrow0}\sup_N
\P\left(
\sup_{\substack{s,t\in[0,T]\\|t-s|\le\delta}}
|G_z(\mu_t^{(N)})-G_z(\mu_s^{(N)})|
>\varepsilon
\right)=0.
\end{equation}
Using the metric in \eqref{eq:metric}, we combine \eqref{eq:maximal-moment} with the preceding equicontinuity estimate to prove tightness of $\{\mu^{(N)}\}_{N\in\N}$ in $C([0,T],\mathcal P(\R))$.
The drift and diffusion estimates obtained under
Assumptions~\ref{ass:A2}--\ref{ass:A3}, together with continuity
of the coefficients, then allow us to pass to the limit in
\eqref{eq:intro-resolvent-equation}, yielding the following result.

\begin{theorem}\label{thm:intro-limit-equation}
Suppose that Assumptions~\ref{ass:A1}--\ref{ass:A3} and Assumption~\ref{ass:I1} hold. Then for every $T<\infty,$ the family of the empirical measure processes $\{\mu^{(N)}\}_{N\in\N}$ 
is tight in $C([0,T],\mathcal P(\R)).$ Moreover, every subsequential limit in distribution $\mu\in C([0,T],\mathcal P(\R))$ satisfies, on one event of probability one, for every $t\in[0,T]$ and $z\in\C^+,$
\begin{equation}\label{eq:intro-limit-equation}
\begin{split}
G_z(\mu_t)
={}&G_z(\mu_0)
+\int_0^t\int_\R\frac{\alpha(u)}{(z-u)^2}\mu_s(\d u)\d s\\
&+\int_0^t\iint_{\R^2}\frac{k(u,v)^2}{(z-u)^2(z-v)}
\mu_s(\d u)\mu_s(\d v)\d s.
\end{split}
\end{equation}
\end{theorem}

Finally, the traced functional free It\^o formula applied to $(z-x_t)^{-1}$ shows that the spectral measure $\mu_{x_t}$ satisfies \eqref{eq:intro-limit-equation}; see Kargin's work  \cite{Kargin2011}. 
Consequently, uniqueness for this measure-valued equation \eqref{eq:intro-limit-equation} identifies
every subsequential limit and yields convergence of the sequence $\{\mu^{(N)}\}_{N\in\N}.$

\begin{corollary}\label{cor:intro-weak-convergence}
Suppose that Assumptions~\ref{ass:A1}--\ref{ass:A3} and Assumption~\ref{ass:I1} hold.
 For every $T<\infty$ and suppose that $\mu_0^{(N)}\to\mu_{x_0}$ in probability as $N\to\infty.$
 If \eqref{eq:intro-limit-equation} has a unique solution with initial value $\mu_{x_0},$ then the family of the empirical measure processes $\{\mu^{(N)}\}_{N\in\N}$ converges in probability as $N\to\infty$ in $C([0,T],\mathcal P(\R))$ to the spectral measure process $\mu_x,$ that is, 
$\mu^{(N)}
\xrightarrow{\P}
\mu_{x}$ as $N\to\infty.$
\end{corollary}
\begin{remark}
Note that the weak convergence arguments require only continuity of the coefficients in place of Assumption~\ref{ass:A1}. In view of Remarks~\ref{rmk:diffusion-condition}, \ref{rmk:drift-condition} and \ref{rmk:initial-condition-weak}, our results extend those of \cite{MP2022}.
\end{remark}

%%%%%%%%%%%%%%%%%%%%%%%%%%%%%%%%%%%%%%%%%%%%
 \subsection{Strong convergence}

Weak convergence of empirical spectral measures controls normalized traces of one-variable test functions, but a fixed number of eigenvalue outliers has vanishing mass in an empirical measure. Strong convergence adds convergence of operator norms and therefore detects such outliers. Following \cite{Male2012}, a sequence of $m$-tuples $(A_1^{(N)},\ldots,A_m^{(N)})$ converges strongly to $(a_1,\ldots,a_m)$ if, for every noncommutative $*$-polynomial $P,$ as $N\to\infty$
\begin{equation}\notag
\frac{1}{N}\tr P(A_1^{(N)},\ldots,A_m^{(N)})
\longrightarrow\tau P(a_1,\ldots,a_m)
\end{equation}
and
\begin{equation}\notag
\|P(A_1^{(N)},\ldots,A_m^{(N)})\|
\longrightarrow\|P(a_1,\ldots,a_m)\|.
\end{equation}
For the solution processes of the matrix-valued SDE~\ref{eq:matrix} and the free SDE~\eqref{eq:free}, we seek a uniform form of this convergence on every compact time interval. Denote $\mathbf t:=(t_1,\ldots,t_m),$ the two required limits are
\begin{equation}\label{eq:strong-trace}
\sup_{\mathbf t\in[0,T]^m}\left|\frac{1}{N}\tr P(X_{t_1}^{(N)},\ldots,X_{t_m}^{(N)})-\tau P(x_{t_1},\ldots,x_{t_m})\right|\longrightarrow0,
\end{equation}
\begin{equation}\label{eq:strong-norm}
\sup_{\mathbf t\in[0,T]^m}\left|\|P(X_{t_1}^{(N)},\ldots,X_{t_m}^{(N)})\|-\|P(x_{t_1},\ldots,x_{t_m})\|\right|\longrightarrow0.
\end{equation}
The two operator norms in \eqref{eq:strong-norm} are taken in the matrix algebra and the limiting von Neumann algebra, respectively.

The study of strong convergence in random matrix theory goes back to Haagerup and Thorbj\o{}rnsen, who proved almost-sure operator-norm convergence for polynomials in independent GUE matrices \cite{HaagerupThorbjornsen2005}. This result was later extended to several important random matrix ensembles: strong asymptotic freeness was established for Wigner and Wishart matrices \cite{CapitaineDonatiMartin2007}, for Gaussian matrices coupled with strongly convergent deterministic matrices \cite{Male2012}, and for Haar-distributed matrices together with deterministic matrices \cite{CollinsMale2014}. The theory was subsequently carried over from random matrices to stochastic processes, with Collins, Dahlqvist, and Kemp proving strong convergence of unitary Brownian motion \cite{CDK2015}. More recently, Banna, Capitaine, and Cébron \cite{BannaCapitaineCebron2025} extended this result to multiplicative Brownian motions on the general linear group, establishing almost-sure strong convergence of their finite-dimensional marginals to the corresponding free multiplicative Brownian motions.

For proving the strong convergence \eqref{eq:strong-norm}, the weak convergence of the initial empirical measures is insufficient. For example, take zero diffusion, $\alpha(u)=-u,$ $x_0=0,$ and $X_0^{(N)}=\operatorname{diag}(1,0,\ldots,0).$ Then for all $t\ge0,$ $x_t=0$ and
\begin{equation}\notag
\mu_t^{(N)}=\left(1-\frac1N\right)\delta_0+\frac1N\delta_{e^{-t}}
\longrightarrow\delta_0=\mu_{x_t},
\end{equation}
whereas
\begin{equation}\notag
\|X_t^{(N)}\|=e^{-t}\qquad\text{and}\qquad\|x_t\|=0.
\end{equation}
Thus the weak initial condition in Assumption~\ref{ass:I1} does not rule out an initial outlier, and strong convergence requires a stronger initial condition.

\medskip\noindent
{\renewcommand{\thetmp}{I-2}\refstepcounter{tmp}\label{ass:I2}%
\textbf{Assumption \thetmp.}} For strong convergence, the initial matrices are deterministic and converge strongly to $x_0$: for every $*$-polynomial $P,$ as $N\to\infty$
\begin{equation}\label{eq:initial-strong}
\frac{1}{N}\tr P(X_0^{(N)})\longrightarrow\tau(P(x_0))\qquad\text{and}\qquad \|P(X_0^{(N)})\|\longrightarrow\|P(x_0)\|.
\end{equation}

Taking $P(u)=u$ in \eqref{eq:initial-strong}, we obtain $\|X_0^{(N)}\|\to\|x_0\|,$ and hence $\sup_N\|X_0^{(N)}\|<\infty.$ Since the initial matrices are deterministic and
\begin{equation}\notag
\frac{1}{N}\tr|X_0^{(N)}|^{2p}\le\|X_0^{(N)}\|^{2p},
\end{equation}
we obtain $U_p<\infty$ for every integer $p\ge1.$

\begin{theorem}\label{thm:intro-strong}
Suppose that Assumptions~\ref{ass:A2}--\ref{ass:A4} and Assumption~\ref{ass:I2} hold. On one event of probability one, \eqref{eq:strong-trace} and \eqref{eq:strong-norm} hold for every $T<\infty,$ every $m\ge1,$ and every noncommutative $*$-polynomial $P.$
\end{theorem}

Our strategy is motivated by Guionnet and Shlyakhtenko \cite[Theorem 6.1]{GuionnetShlyakhtenko2009}, where they studied the strong convergence of matrix-valued diffusions. We first construct the Euler approximations to the matrix-valued SDE \eqref{eq:matrix} and the free SDE \eqref{eq:free} for any given step size. Then since Male's theorem \cite[Theorem 1.6]{Male2012} gives strong convergence of the GUE tuple, we can obtain the strong convergence of the Euler schemes. Next, we prove that the free Euler method converge to the solution of the free SDE \eqref{eq:free} as the step size tends to zero in the operator norm. And the matrix-valued Euler method converge to the solution of the matrix-valued SDE \eqref{eq:matrix} in the operator norm as $N\to\infty$ on one event of probability one for all sufficiently small dyadic step sizes. Finally, combining the above results we can prove Theorem \ref{thm:intro-strong}. 

The operator-norm bounds place the matrix and free spectra in a common compact interval on every finite time horizon. Uniform polynomial approximation of the resolvent on that interval, followed by \eqref{eq:strong-trace}, yields convergence of the Cauchy transforms uniformly in time. Hence the above theorem also removes the uniqueness assumption required in Corollary \ref{cor:intro-weak-convergence}.

\begin{corollary}\label{cor:intro-strong-weak}
Under Assumptions~\ref{ass:A2}--\ref{ass:A4} and Assumption~\ref{ass:I2}, the family of the empirical measure processes $\{\mu^{(N)}\}_{N\in\N}$ converges almost surely as $N\to\infty$ in $C([0,T],\mathcal P(\R))$ to the spectral measure process $\mu_x$ for every $T<\infty.$
\end{corollary}

\subsection{Organization of the paper}
Section~\ref{sec:existence} proves global well-posedness for the free and matrix-valued SDE in
Theorems~\ref{thm:intro-free-global}
and~\ref{thm:intro-matrix-global}, respectively, together with the moment estimates. It also establishes the uniform operator-norm bound for the solution of the matrix-valued SDE in Theorem~\ref{thm:matrix-uniform-bound}.
Section~\ref{sec:weak} proves the  equation of Cauchy transform for the empirical measure processes in Proposition~\ref{prop:intro-resolvent}, followed by tightness and identification of subsequential limits in Theorem~\ref{thm:intro-limit-equation}.
Corollary~\ref{cor:intro-weak-convergence} then gives the weak convergence
in probability under uniqueness of the limiting measure-valued equation.
Section~\ref{sec:strong} uses Euler approximation to prove
the almost sure strong convergence, uniform on compact
time intervals, in Theorem~\ref{thm:intro-strong}.
Under the stronger assumptions of that theorem,
Corollary~\ref{cor:intro-strong-weak}  yields almost sure
weak convergence without requiring uniqueness of the limiting measure-valued equation.

%%%%%%%%%%%%%%%%%%%%%%%%%%%%%%%%%%%%%%%%%%%%
\section{Existence, uniqueness, and uniform bounds}\label{sec:existence}

In this section, we establish the gobal well-posedness of free SDE~\eqref{eq:free} and matrix-valued SDE~\eqref{eq:matrix} under Assumptions~\ref{ass:A1}--\ref{ass:A3}. For any open interval $I\subset\R$ and $f\in C^2(I;\C),$ we define the divided difference of $f'$ as $D_f$ on $I^2$ by
\begin{equation}\label{eq:divided}
\begin{split}
D_f(u,v)&=\frac{f'(u)-f'(v)}{u-v},\qquad u,v\in I,\quad u\ne v,\\
D_f(u,u)&=f''(u),\qquad u\in I.
\end{split}
\end{equation}
The identity $D_f(u,v)=\int_0^1 f''(v+r(u-v))\d r$ shows that $D_f$ is continuous.

\subsection{The free stochastic differential equation}\label{subsec:free-SDE}
Before proving Theorem~\ref{thm:intro-free-global}, we first introduce a useful tool, the traced functional free It\^o formula. Let $T<\infty$ and suppose that $x=\{x_t\}_{0\le t\le T}$ is an adapted, norm-continuous, self-adjoint free It\^o process satisfies \eqref{eq:free}.
Suppose that Assumption~\ref{ass:A1} and the symmetry in \eqref{eq:symmetry-growth} hold. Let $I\subset\R$ be an open interval containing the spectra of $x_t$ for all $t\in[0,T],$ and let $f\in C^2(I;\C).$ Denote
\begin{equation}\notag
u_t=\sum_{i=1}^{\ell}\beta_i(x_t)\otimes\gamma_i(x_t)^{\mathrm{op}},
\qquad
\partial f'(x_t)=D_f(x_t\otimes1,1\otimes x_t^{\mathrm{op}}),
\end{equation}
where $a^{\mathrm{op}}$ denotes the copy of $a$ in the opposite algebra, $\tau^{\mathrm{op}}(a^{\mathrm{op}})=\tau(a),$ and the second expression is defined by joint continuous functional calculus. 
By \cite[Theorem 3.5.3]{Nikitopoulos}, we have the following functional free It\^o formula:
\begin{equation}\label{eq:free-ito-formula-general}
\begin{split}
\tau(f(x_t))
&=\tau(f(x_0))+\int_0^t\tau\bigl(f'(x_s)\alpha(x_s)\bigr)\d s\\
&\quad+\frac12\int_0^t(\tau\otimes\tau^{\mathrm{op}})
\bigl(u_s^{\mathrm{flip}}\,\partial f'(x_s)\,u_s\bigr)\d s.
\end{split}
\end{equation}
Here $(a\otimes b^{\mathrm{op}})^{\mathrm{flip}}=b\otimes a^{\mathrm{op}},$ and extended linearly. The symmetry in \eqref{eq:symmetry-growth} and the real-valued coefficients imply $u_s^{\mathrm{flip}}=u_s=u_s^*.$ Thus Remark 3.5.4 in \cite{Nikitopoulos} expresses the tensor-trace term as
\begin{equation}\notag
(\tau\otimes\tau^{\mathrm{op}})
\bigl(u_s^{\mathrm{flip}}\,\partial f'(x_s)\,u_s\bigr)
=\iint_{I^2}D_f(u,v)\,\rho_{x_s,u_s}(\d u,\d v).
\end{equation}

We now compute this measure for our coefficients. For Borel sets $B,C\subseteq\R,$ the joint spectral projection of $x_t\otimes1$ and $1\otimes x_t^{\mathrm{op}}$ on $B\times C$ is $\mathbf1_B(x_t)\otimes\mathbf1_C(x_t)^{\mathrm{op}}.$ Hence, by the spectral theorem, we obtain 
\begin{equation}\label{eq:rho}
  \begin{split}
    \rho_{x_t,u_t}(B\times C)
&=(\tau\otimes\tau^{\mathrm{op}})\!\left(u_t^*\bigl(\mathbf1_B(x_t)\otimes\mathbf1_C(x_t)^{\mathrm{op}}\bigr)u_t\right)\\
&=\sum_{i,j=1}^{\ell}\left(\int_B\beta_i(u)\beta_j(u)\,\mu_{x_t}(\d u)\right)
\left(\int_C\gamma_i(v)\gamma_j(v)\,\mu_{x_t}(\d v)\right)\\
&=\iint_{B\times C}\sum_{i,j=1}^{\ell}\beta_i(u)\gamma_i(v)\beta_j(u)\gamma_j(v)\,\mu_{x_t}(\d u)\mu_{x_t}(\d v)\\
&=\iint_{B\times C}\left(\sum_{i=1}^{\ell}\beta_i(u)\gamma_i(v)\right)^2\mu_{x_t}(\d u)\mu_{x_t}(\d v)\\
&=\iint_{B\times C}k(u,v)^2\,\mu_{x_t}(\d u)\mu_{x_t}(\d v),
  \end{split}
\end{equation}
where the last equality uses \eqref{eq:kernel}. Since the equality holds for all Borel rectangles,
\begin{equation}\notag
\rho_{x_t,u_t}(\d u,\d v)=k(u,v)^2\mu_{x_t}(\d u)\mu_{x_t}(\d v).
\end{equation}
Substituting into the preceding traced functional free It\^o formula \eqref{eq:free-ito-formula-general} yields
\begin{equation}\label{eq:free-ito}
\frac{\d }{\d t}\tau\bigl(f(x_t)\bigr)=\tau\bigl(\alpha(x_t)f'(x_t)\bigr)+\frac12\iint_{I^2} k(u,v)^2D_f(u,v)\,\mu_{x_t}(\d u)\mu_{x_t}(\d v).
\end{equation}

We need the following inductive result for the Catalan numbers, which will be applied to the proof of Theorem \ref{thm:intro-free-global}. 
\begin{lemma}\label{lem:Catalan-convolution}
For every integer $p\ge0,$ let $\operatorname{Cat}_p=\frac1{p+1}\binom{2p}{p}$ be the Catalan number. Denote
\begin{equation}\notag
b_{2p}=\operatorname{Cat}_p,\qquad b_{2p+1}=\sqrt{\operatorname{Cat}_p\operatorname{Cat}_{p+1}}.
\end{equation}
Then, for every integer $n\ge0,$
\begin{equation}\label{eq:Catalan}
\sum_{j=0}^{2n}b_jb_{2n-j}\le2\operatorname{Cat}_{n+1}-\operatorname{Cat}_n.
\end{equation}
\end{lemma}

\begin{proof}
For $n\ge1,$ the Cauchy-Schwarz inequality implies
\begin{equation}\notag
\begin{split}
\sum_{r=0}^{n-1}b_{2r+1}b_{2n-2r-1}
&=\sum_{r=0}^{n-1}
\sqrt{\operatorname{Cat}_r\operatorname{Cat}_{r+1}\operatorname{Cat}_{n-r-1}\operatorname{Cat}_{n-r}}\\
&\le\left(\sum_{r=0}^{n-1}\operatorname{Cat}_r\operatorname{Cat}_{n-r}\right)^{1/2}
\left(\sum_{r=0}^{n-1}\operatorname{Cat}_{r+1}\operatorname{Cat}_{n-r-1}\right)^{1/2}.
\end{split}
\end{equation}
By the convolution formula $\sum_{r=0}^{n}\operatorname{Cat}_r\operatorname{Cat}_{n-r}=\operatorname{Cat}_{n+1}$ \cite[Chapter 2]{MingoSpeicher2017}, each sum in the preceding product equals $\operatorname{Cat}_{n+1}-\operatorname{Cat}_n.$ Hence the odd-index terms satisfy
\begin{equation}\notag
\sum_{r=0}^{n-1}b_{2r+1}b_{2n-2r-1}\le\operatorname{Cat}_{n+1}-\operatorname{Cat}_n,
\end{equation}
and the even-index terms satisfy
\begin{equation}\notag
\sum_{r=0}^{n}b_{2r}b_{2n-2r}
=\sum_{r=0}^{n}\operatorname{Cat}_r\operatorname{Cat}_{n-r}
=\operatorname{Cat}_{n+1}.
\end{equation}
Adding the odd- and even-index estimates proves \eqref{eq:Catalan}; the case $n=0$ is immediate.
\end{proof}

\begin{proof}[Proof of Theorem~\ref{thm:intro-free-global}]
By \cite[Corollary 1.13 and Example 4.12]{JKN2026}, Assumption \textup{(A-1)} and \eqref{eq:diffusion-self-adjoint} allow us to obtain a unique maximal adapted norm-continuous self-adjoint solution
\begin{equation}\notag
x:[0,T_0)\longrightarrow\CA^{\mathrm{sa}}.
\end{equation}
Moreover, if $T_0<\infty,$ then $\|x_t\|\to\infty$ as $t\uparrow T_0.$

Fix $T<T_0.$ By Assumption~\ref{ass:A1} and norm continuity of $x,$ the coefficient processes are bounded and norm-continuous on $[0,T],$ so $x$ is a self-adjoint free It\^o process. For an integer $n\ge2,$ apply \eqref{eq:free-ito} to $f(u)=u^n.$ Since $D_f(u,v)=n\sum_{j=0}^{n-2}u^jv^{n-2-j},$ we obtain
\begin{equation}\label{eq:free-moment-identity}
\frac{\d }{\d t}\tau(x_t^n)
=n\tau(\alpha(x_t)x_t^{n-1})
+\frac n2\sum_{j=0}^{n-2}\iint k(u,v)^2u^jv^{n-2-j}\mu_{x_t}(\d u)\mu_{x_t}(\d v).
\end{equation}
Write $m_j(t):=\tau(|x_t|^j)$ for $j\ge0.$ By \eqref{eq:free-moment-identity}, Assumption~\ref{ass:A1}, and norm continuity of $x,$ we have $m_{2p}\in C^1([0,T])$ for every $p\ge1.$ The drift bound \eqref{eq:radial} implies
\begin{equation}\notag
2p\,\tau(\alpha(x_t)x_t^{2p-1})
=2p\int u\alpha(u)|u|^{2p-2}\mu_{x_t}(\d u)
\le2pc_\alpha\bigl(m_{2p-2}(t)+m_{2p}(t)\bigr).
\end{equation}
For $0\le j\le2p-2,$ the growth bound in \eqref{eq:symmetry-growth} implies
\begin{equation}\notag
\begin{split}
&\left|\iint k(u,v)^2u^jv^{2p-2-j}\mu_{x_t}(\d u)\mu_{x_t}(\d v)\right|\\
&\quad\le K\iint(1+u^2+v^2)|u|^j|v|^{2p-2-j}\mu_{x_t}(\d u)\mu_{x_t}(\d v)\\
&\quad=K\bigl(m_j(t)m_{2p-2-j}(t)+m_{j+2}(t)m_{2p-2-j}(t)+m_j(t)m_{2p-j}(t)\bigr).
\end{split}
\end{equation}
Substituting these estimates into \eqref{eq:free-moment-identity} with $n=2p$ yields
\begin{equation}\label{eq:free-recursion}
\begin{split}
m_{2p}'(t)\le{}&2pc_\alpha\bigl(m_{2p-2}(t)+m_{2p}(t)\bigr)+pK\sum_{j=0}^{2p-2}\bigl(m_j(t)m_{2p-2-j}(t)\\
&+m_{j+2}(t)m_{2p-2-j}(t)+m_j(t)m_{2p-j}(t)\bigr).
\end{split}
\end{equation}

Denote
\begin{equation}\notag
S(t):=(2+\|x_0\|^2)e^{(2c_\alpha+12K+1)t}-1.
\end{equation}
Then $S(0)=1+\|x_0\|^2$ and $S'=(2c_\alpha+12K+1)(1+S).$ We prove by induction on $p$ that
\begin{equation}\label{eq:Catalan-bound}
m_{2p}(t)\le\operatorname{Cat}_pS(t)^p,
\qquad p\ge0,\quad 0\le t\le T.
\end{equation}
The case $p=0$ follows from $m_0=1=\operatorname{Cat}_0.$ Fix an integer $p\ge1$ and assume that $m_{2r}(t)\le\operatorname{Cat}_rS(t)^r$ for every integer $0\le r<p$ and every $t\in[0,T].$ Since $\tau$ is a state,
\begin{equation}\notag
m_{2p}(0)\le\|x_0\|^{2p}<\operatorname{Cat}_pS(0)^p.
\end{equation}
If \eqref{eq:Catalan-bound} fails at $p,$ continuity of $m_{2p}$ ensures that there is a first time $t_0\in(0,T]$ such that
\begin{equation}\label{eq:fisrt-time}
m_{2p}(t_0)=\operatorname{Cat}_pS(t_0)^p\quad \text{and}\quad m_{2p}(t)<\operatorname{Cat}_pS(t)^p\ \text{for all}\ 0\le t<t_0.
\end{equation}
Then, letting $\{b_j\}_{j\ge0}$ be the sequence in Lemma~\ref{lem:Catalan-convolution}, we have $m_{2r}(t_0)\le\operatorname{Cat}_rS(t_0)^r=b_{2r}S(t_0)^r$ for every integer $0\le r\leq p.$ The Cauchy-Schwarz inequality therefore implies, for $0\le r\le p-1,$
\begin{equation}\notag
m_{2r+1}(t_0)
\le\sqrt{m_{2r}(t_0)m_{2r+2}(t_0)}
\le b_{2r+1}S(t_0)^{r+1/2}.
\end{equation}
Thus $m_j(t_0)\le b_jS(t_0)^{j/2}$ for $0\le j\le2p.$

In the following calculation, write $S=S(t_0).$ Substituting the moment bounds into \eqref{eq:free-recursion} and using \eqref{eq:Catalan} with $n=p-1$ and $n=p,$ together with $\operatorname{Cat}_{p-1}\le\operatorname{Cat}_p$ and $\operatorname{Cat}_{p+1}\le4\operatorname{Cat}_p,$ we obtain
\begin{equation}\notag
\begin{split}
m_{2p}'(t_0)
&\le2pc_{\alpha}S^{p-1}(b_{2p-2}+b_{2p}S)\\
&\quad+pKS^{p-1}\sum_{j=0}^{2p-2}
\bigl[b_jb_{2p-2-j}+S(b_{j+2}b_{2p-2-j}+b_jb_{2p-j})\bigr]\\
&\le2pc_{\alpha}S^{p-1}(\operatorname{Cat}_{p-1}+\operatorname{Cat}_pS)\\
&\quad+pKS^{p-1}\bigl[2\operatorname{Cat}_p-\operatorname{Cat}_{p-1}
+4S(\operatorname{Cat}_{p+1}-\operatorname{Cat}_p)\bigr]\\
&\le p\operatorname{Cat}_pS^{p-1}
\bigl[(2c_{\alpha}+2K)+(2c_{\alpha}+12K)S\bigr],
\end{split}
\end{equation}
where we used $\sum_{j=0}^{2p-2}b_{j+2}b_{2p-2-j}\le\sum_{j=0}^{2p}b_jb_{2p-j}-b_0b_{2p}\le2(\operatorname{Cat}_{p+1}-\operatorname{Cat}_p)$; the same bound applies to $\sum_{j=0}^{2p-2}b_jb_{2p-j}$ after reindexing. Using $S'=(2c_\alpha+12K+1)(1+S),$ we conclude that
\begin{equation}\notag
\left.\frac{\d }{\d t}(m_{2p}-\operatorname{Cat}_pS^p)\right|_{t=t_0}
\le-p\operatorname{Cat}_pS(t_0)^{p-1}\bigl(10K+1+S(t_0)\bigr)<0.
\end{equation}
This contradicts \eqref{eq:fisrt-time}, which requires the derivative at $t_0$ to be nonnegative. The induction is complete.

Since $T<T_0$ is arbitrary, \eqref{eq:Catalan-bound} holds for every $0\le t<T_0.$ Note that $\operatorname{Cat}_p\le4^p.$ Then we have 
\begin{equation}\notag
\|x_t\|=\lim_{p\to\infty}m_{2p}(t)^{1/(2p)}
\le2\sqrt{S(t)},\qquad 0\le t<T_0.
\end{equation}
If $T_0<\infty,$ monotonicity of $S$ implies $\sup_{0\le t<T_0}\|x_t\|\le2\sqrt{S(T_0)}<\infty,$ a contradiction. Hence $T_0=\infty,$ and the maximal solution is the unique global solution.
\end{proof}

%%%%%%%%%%%%%%%%%%%%%%%%%%%%%%%%%%%%%%%%%%%%
\subsection{The matrix-valued stochastic differential equation}
We next introduce the matrix analogue of the traced functional It\^o formula from Subsection~2.1, which will be used to derive the moment estimates below and the Cauchy-transform equation in Section~\ref{sec:weak}.

Suppose that $X^{(N)}=\{X_t^{(N)}\}_{0\le t\le T}$ is a continuous adapted Hermitian matrix-valued It\^o process \cite[Definition A.3]{Nikitopoulos} satisfies \eqref{eq:matrix}. Suppose that Assumption~\ref{ass:A1} and the symmetry in \eqref{eq:symmetry-growth} hold. Let $I\subset\R$ be a fixed open interval containing the spectra of $X_t^{(N)}$ for all $t\in[0,T]$ almost surely, and let $f\in C^2(I;\C).$ Denote
\begin{equation}\notag
u_t^{(N)}=\sum_{i=1}^{\ell}\beta_i(X_t^{(N)})\otimes\gamma_i(X_t^{(N)})^{\mathrm{op}},
\qquad
\tr^{\mathrm{op}}(A^{\mathrm{op}})=\tr(A),
\end{equation}
and use the same divided-difference and flip operations as above. The tensor process $u_t^{(N)}$ is distinct from the scalar coordinate $u$ in $D_f(u,v).$
Since its trace is normalized, \cite[Corollary A.12 ]{Nikitopoulos} takes the following form in our notation:
\begin{equation}\notag
\begin{split}
\d \left(\frac1N\tr f(X_t^{(N)})\right)
&=\frac1N\tr\bigl(f'(X_t^{(N)})\d X_t^{(N)}\bigr)\\
&\quad+\frac1{2N^2}(\tr\otimes\tr^{\mathrm{op}})
\bigl((u_t^{(N)})^*\,\partial f'(X_t^{(N)})\,u_t^{(N)}\bigr)\d t.
\end{split}
\end{equation}
Using cyclicity of the trace, and recalling $\kappa(u)=k(u,u)$ from \eqref{eq:kernel}, we obtain
\begin{equation}\notag
\frac1N\tr\bigl(f'(X_t^{(N)})\d X_t^{(N)}\bigr)
=\langle\mu_t^{(N)},\alpha f'\rangle\d t
+\frac1N\tr\bigl(\kappa(X_t^{(N)})f'(X_t^{(N)})\d W_t^{(N)}\bigr).
\end{equation}
Then applying \eqref{eq:rho} pathwise with $\tau$ replaced by $N^{-1}\tr$ yields
\begin{equation}\label{eq:matrix-ito}
\d \langle\mu_t^{(N)},f\rangle
=\langle\mu_t^{(N)},\alpha f'\rangle\d t
+\frac12\iint_{I^2} k(u,v)^2D_f(u,v)\mu_t^{(N)}(\d u)\mu_t^{(N)}(\d v)\d t
+\d M_{f,t}^{(N)}
\end{equation}
where
\begin{equation}\label{eq:matrix-mart}
M_{f,t}^{(N)}=\frac1N\tr\int_0^t\kappa(X_s^{(N)})f'(X_s^{(N)})\d W_s^{(N)}.
\end{equation}

\begin{proof}[Proof of Theorem~\ref{thm:intro-matrix-global}]
We divide the proof into three steps. \emph{Step 1. Local existence and uniqueness.} Fix $N$ and identify $\mathbb M_N^{\mathrm{sa}},$ equipped with the Hilbert--Schmidt norm, with $\R^{N^2}.$
From Assumption~\ref{ass:A1} and \cite[Theorem 3.5.1]{AP2016}, it follows that the drift term $A\mapsto\alpha(A)$ and the finitely many diffusion terms $A\mapsto N^{-1/2}T_A(H_d),$ $1\le d\le N^2,$ are locally Lipschitz in the Hilbert--Schmidt norm. Since $\alpha$ is real-valued and \eqref{eq:diffusion-self-adjoint} holds, the classical SDE theory \cite[Chapter IV, Sections 2-3]{IW1989} shows that there is a unique maximal continuous Hermitian strong solution $X_t^{(N)}$; denote its maximal lifetime by $T_0^{(N)}.$ 
Moreover, almost surely on $\{T_0^{(N)}<\infty\},$
\begin{equation}\label{eq:explosion}
\|X_t^{(N)}\|\longrightarrow\infty
\qquad\text{as }t\uparrow T_0^{(N)}.
\end{equation}

\emph{Step 2. Global existence.} By Assumption~\ref{ass:A1} and path continuity, $X^{(N)}$ is a local matrix It\^o process on $[0,T_0^{(N)}).$ For $j\ge0$ and $0\le t<T_0^{(N)},$ write $m_j^{(N)}(t):=\frac1N\tr|X_t^{(N)}|^j.$ For an integer $p\ge1,$ we may apply the traced functional matrix It\^o formula \eqref{eq:matrix-ito} with $f(u)=u^{2p}.$ By \eqref{eq:radial} and the growth bound in \eqref{eq:symmetry-growth}, the calculation leading to \eqref{eq:free-recursion} therefore yields
\begin{equation}\label{eq:matrix-recursion}
\begin{split}
\d  m_{2p}^{(N)}(t)
&\le\Bigl\{2pc_\alpha\bigl(m_{2p-2}^{(N)}(t)+m_{2p}^{(N)}(t)\bigr)+pK\sum_{j=0}^{2p-2}\Bigl[m_j^{(N)}(t)m_{2p-2-j}^{(N)}(t)\\
&\qquad+m_{j+2}^{(N)}(t)m_{2p-2-j}^{(N)}(t)+m_j^{(N)}(t)m_{2p-j}^{(N)}(t)\Bigr]\Bigr\}\d t
+\d M_{f,t}^{(N)}.
\end{split}
\end{equation}
H\"older's inequality and $|u|^{r+s}\le1+|u|^{2p}$ for $r+s\le2p$ imply
\begin{equation}\label{eq:moment-product}
m_r^{(N)}(t)m_s^{(N)}(t)\le m_{r+s}^{(N)}(t)\le1+m_{2p}^{(N)}(t),\qquad r,s\ge0,\quad r+s\le2p.
\end{equation}
With $c_p$ as defined in Theorem~\ref{thm:intro-matrix-global}, inequalities \eqref{eq:matrix-recursion} and \eqref{eq:moment-product} bound the drift of $m_{2p}^{(N)}$ by $c_p(1+m_{2p}^{(N)}).$ Then, the It\^o product rule gives
\begin{equation}\label{eq:matrix-weighted-moment}
\begin{split}
\d \!\left[e^{-c_pt}\bigl(1+m_{2p}^{(N)}(t)\bigr)\right]
&=-c_pe^{-c_pt}\bigl(1+m_{2p}^{(N)}(t)\bigr)\d t
+e^{-c_pt}\d  m_{2p}^{(N)}(t)\\
&\le e^{-c_pt}\d M_{f,t}^{(N)}.
\end{split}
\end{equation}

For $R>0,$ let $T_R=\inf\{0\le t<T_0^{(N)}:\|X_t^{(N)}\|\ge R\}\wedge T_0^{(N)}.$ By \eqref{eq:explosion} and path continuity, $T_R\uparrow T_0^{(N)}$ as $R\to\infty.$ The covariance identities in \eqref{eq:covariance} and Assumption~\ref{ass:A1} imply, for every $t<\infty,$
\begin{equation}\label{eq:stopped-martingale}
  \begin{split}
\E\left|\int_0^{t\wedge T_R}
e^{-c_ps}\,\d M_{f,s}^{(N)}\right|^2
&=\frac1{N^2}\E\left|
\tr\int_0^{t\wedge T_R}
e^{-c_ps}\kappa(X_s^{(N)})f'(X_s^{(N)})
\,\d W_s^{(N)}\right|^2\\
&=\frac1{N^3}\E\int_0^{t\wedge T_R}
e^{-2c_ps}\tr\!\left(
\kappa(X_s^{(N)})^2|f'(X_s^{(N)})|^2
\right)\d s\\
&=\frac1{N^2}\E\int_0^{t\wedge T_R}
e^{-2c_ps}
\langle\mu_s^{(N)},\kappa^2|f'|^2\rangle\,\d s\\
&\le\frac{t}{N^2}
\sup_{|u|\le R}|\kappa(u)\cdot 2pu^{2p-1}|^2<\infty.
\end{split}
\end{equation}
Hence $\int_0^{\,\cdot\wedge T_R}e^{-c_ps}\,\d M_{f,s}^{(N)}$ is a square-integrable martingale on every finite time interval. For an integer $n\ge1,$ let $E_n=\{\|X_0^{(N)}\|\le n\}\in\mathcal F_0^{(N)}$ and take $R>n.$
Integrating \eqref{eq:matrix-weighted-moment} up to $t\wedge T_R,$ multiplying by $\unit_{E_n},$ and taking expectations therefore yields
\begin{equation}\label{eq:localized-moment}
\E\!\left[\unit_{E_n}e^{-c_p(t\wedge T_R)}\bigl(1+m_{2p}^{(N)}(t\wedge T_R)\bigr)\right]\le\E\!\left[\unit_{E_n}\bigl(1+m_{2p}^{(N)}(0)\bigr)\right] \le(1+n^{2p})\P(E_n).
\end{equation}
For arbitrary $T>0,$ on the event $E_n\cap\{T_R\le T\},$ the definition of $T_R,$ the explosion alternative, and path continuity imply $T_R<T_0^{(N)}$ and $\|X_{T_R}^{(N)}\|=R.$ Consequently, $m_2^{(N)}(T_R)=N^{-1}\tr|X_{T_R}^{(N)}|^2\ge N^{-1}\|X_{T_R}^{(N)}\|^2=N^{-1}R^2.$ Chebyshev's inequality and \eqref{eq:localized-moment} with $p=1$ then imply
\begin{equation}\notag
\begin{split}
\P(E_n\cap\{ T_R\le T\})&\le \P(\unit_{E_n}m_2^{(N)}(T\wedge T_R)\ge \frac{R^2}{N})\\
&\le\frac{N}{R^2}\E\!\left[\unit_{E_n}m_2^{(N)}(T\wedge T_R)\right]\\
&\le\frac{Ne^{c_1T}(1+n^2)\P(E_n)}{R^2}.
\end{split}
\end{equation}
Since $T_R\le T_0^{(N)},$ we conclude that
\begin{equation}\notag
\P(E_n\cap\{T_0^{(N)}\le T\})
\le\frac{Ne^{c_1T}(1+n^2)\P(E_n)}{R^2}\longrightarrow0
\qquad\text{as }R\to\infty.
\end{equation}
Letting $n\to\infty$ and then using the fact $T>0$ was arbitrary, we obtain $\P(T_0^{(N)}<\infty)=0.$ Hence $T_0^{(N)}=\infty$ almost surely. Local pathwise uniqueness then implies uniqueness of the global solution.

\emph{Step 3. Moment and maximal estimates.} Since $U_p=\sup_N\E\frac{1}{N}\tr|X_0^{(N)}|^{2p}<\infty,$ it follows from \eqref{eq:matrix-weighted-moment} and \eqref{eq:stopped-martingale} that $e^{-c_pt}(1+m_{2p}^{(N)}(t))$ is a nonnegative supermartingale \cite[Chapter 9]{Kallenberg2021}. Hence, we obtain
\begin{equation}\label{eq:moment}
1+\E m_{2p}^{(N)}(t)\le e^{c_pt}\bigl(1+\E m_{2p}^{(N)}(0)\bigr),
\end{equation}
which proves the uniform moment bound \eqref{eq:moment-uniform-bound}.

For $T<\infty$ and $A>0,$ apply the maximal inequality for nonnegative supermartingales \cite[Chapter 9]{Kallenberg2021} with threshold $e^{-c_pT}(1+A)$ to obtain
\begin{equation}\notag
\begin{split}
\P\!\left(\sup_{0\le t\le T}m_{2p}^{(N)}(t)>A\right)&\le\P\!\left(\sup_{0\le t\le T}\left\{e^{-c_pt}\bigl(1+m_{2p}^{(N)}(t)\bigr)\right\}>e^{-c_pT}(1+A)\right)\\
&\le\frac{e^{c_pT}\bigl(1+\E m_{2p}^{(N)}(0)\bigr)}{1+A}
\le\frac{e^{c_pT}(1+U_p)}{1+A}.
\end{split}
\end{equation}
Taking the supremum over $N$ and then letting $A\to\infty,$ we conclude that the normalized moments are uniformly bounded in probability on $[0,T].$
\end{proof}

%%%%%%%%%%%%%%%%%%%%%%%%%%%%%%%%%%%%%%%%%%%%
\subsection{Uniform operator-norm bounds for the solution of the matrix-valued SDE}\label{subsec:matrix-bound}
  We first introduce an important estimate for matrix-valued stochastic integrals.
For a real continuous local martingale $M,$ let $\langle M\rangle_t$ denote its quadratic variation at time $t.$
  \begin{proposition}\label{prop:matrix-exp}
    Let $t_0\ge0$ and $\Delta t>0.$ On the time interval $[t_0,t_0+\Delta t],$ let
\begin{equation}\notag
I_t^{(N)}=\sum_{i=1}^\ell \int_{t_0}^t A_{i,s}\d W_s^{(N)}B_{i,s}.
\end{equation}
Suppose that $A_{i,s},B_{i,s}$ are predictable processes satisfying $\int_{t_0}^{t_0+\Delta t}
\|A_{i,s}\|^2\|B_{i,s}\|^2\,\d s<\infty$ almost surely,
and that $H\mapsto\sum_{i=1}^\ell A_{i,s}HB_{i,s}$ preserves Hermitian matrices almost everywhere. Then, for every deterministic $M>0$ and $r_0\ge0$
\begin{equation}\label{eq:matrix-exp-integrated}
\begin{split}
&\P\!\left(\sup_{t_0\le t\le t_0+\Delta t}\|I_t^{(N)}\|>r_0,\, \sup_{\substack{\xi\in\mathbb C^N\\\|\xi\|=1}}\langle\xi^*I^{(N)}\xi\rangle_{t_0+\Delta t}\le M/N\right)\\
&\qquad\le 2\exp\!\left(2N\log9-\frac{Nr_0^2}{8M}\right).
\end{split}
\end{equation}
Moreover, if $\langle \xi^*I^{(N)}\xi \rangle_{t_0+\Delta t}=0$
almost surely for every deterministic unit vector $\xi,$
then $I_t^{(N)}=0$ for all $t\in[t_0,t_0+\Delta t],$ almost surely.
  \end{proposition}
  
\begin{proof}
  Recall that $H_1,\ldots,H_{N^2}$ is an orthonormal basis of $\mathbb M_N^{\mathrm{sa}}$ for the real inner product $\Tr(AB).$
   By \eqref{eq:W}, for $t \in [t_0,t_0+\Delta t]$ we have 
\begin{equation}\notag
I_t^{(N)} = \frac{1}{\sqrt{N}} \sum_{d=1}^{N^2} \int_{t_0}^t \left( \sum_{i=1}^\ell  A_{i, s} H_d B_{i, s} \right) d B_d(s),
\end{equation}
which is a finite-dimensional It\^o stochastic integral.
Since
\begin{equation}\notag
\int_{t_0}^{t_0+ \Delta t} \frac{1}{N} \sum_{d=1}^{N^2}\left\|\sum_{i=1}^{\ell} A_{i,s}H_dB_{i,s}\right\|_\mathrm{HS}^2 \d s \le \ell N \sum_{i=1}^{\ell} \int_{t_0}^{t_0+ \Delta t} \|A_{i,s}\|^2\|B_{i,s}\|^2 \d s <\infty,
\end{equation}
 the stochastic integral $I^{(N)}$ is well-defined, and it gives a continuous, matrix-valued local martingale.  And it is easy to see that $I^{(N)}$ is Hermitian.
 
By \cite[Corollary 4.2.13]{Vershynin2018}, there exists a deterministic $1/4$-net $\mathcal V_N$ of the unit sphere in $\C^N$ such that
\begin{equation}\label{eq:matrix-net}
|\mathcal V_N|\le9^{2N}\ \text{and}\ \|H\|\le2\max_{\xi\in\mathcal V_N}|\xi^*H\xi|\ \text{when}\ H=H^*.
\end{equation}
The exponential inequality \cite[Chapter~IV]{RevuzYor1999} therefore gives
\begin{equation}\notag
\begin{split}
\P&\left(\sup_{t_0\le t\le t_0+\Delta t}\|I_t^{(N)}\|>r_0, \sup_{\|\xi\|=1}\langle\xi^*I^{(N)}\xi\rangle_{t_0+\Delta t}\le M/N \right)
\\&\le\sum_{\xi\in\mathcal V_N}\P\!\left(\sup_{t_0\le t\le t_0+ \Delta t}|\xi^*I^{(N)}_t\xi|\ge r_0/2,\ \langle \xi^*I^{(N)}\xi\rangle_{t_0+\Delta t}\le M/N\right)\\
&\le 2 |\mathcal V_N|\exp \left(-\frac{Nr_0^2}{8M}\right)\le2 \exp \left( 2N\log9- \frac{Nr_0^2}{8M} \right).
\end{split}
\end{equation}

Moreover, if $\langle \xi^*I^{(N)}\xi \rangle_{t_0+\Delta t}=0$
almost surely for every deterministic unit vector $\xi,$ then by \eqref{eq:matrix-net}, we have 
\begin{equation}\notag
\|I_t^{(N)}\|
\le2\max_{\xi\in\mathcal V_N}|\xi^*I_t^{(N)}\xi|
=0,
\end{equation}
which completes the proof.
\end{proof}

\begin{proof}[Proof of Theorem~\ref{thm:matrix-uniform-bound}]
Fix $T>0$ and $N,$ and write the solution of matrix-valued SDE \eqref{eq:matrix} as $X:=X^{(N)}.$ Put $R=4(1+B^2).$
For $\lambda>0$ to be chosen later, let
\begin{equation}\notag
T_R=\inf\{0\le t\le T:e^{-\lambda t}(1+\|X_t\|^2)\ge R\}.
\end{equation}
Since $1+\|X_0\|^2\le R/4,$ the continuity of $\|X_\cdot\|$ gives $1+\|X_s\|^2\le Re^{\lambda s}$ for $0\le s\le T\wedge T_R$ and $e^{-\lambda T_R}(1+\|X_{T_R}\|^2)=R$ when $0\le T_R\le T.$

The It\^o product rule applied to \eqref{eq:matrix}, together with
\eqref{eq:covariance}, yields
\begin{equation}\label{eq:matrix-stopped-square}
\begin{split}
X_{t\wedge T_R}^{\,2}
={}&X_0^2+2\int_0^{t\wedge T_R}X_s\alpha(X_s)\d s\\
&+\frac1N\sum_{i,j=1}^{\ell}\int_0^{t\wedge T_R}
\tr\!\bigl(\gamma_i(X_s)\beta_j(X_s)\bigr)
\beta_i(X_s)\gamma_j(X_s)\d s\\
&+\sum_{i=1}^{\ell}\int_0^{t\wedge T_R}
\bigl[
X_s\beta_i(X_s)\,\d W_s^{(N)}\,\gamma_i(X_s)
+\beta_i(X_s)\,\d W_s^{(N)}\,\gamma_i(X_s)X_s
\bigr]\\
=:{}&X_0^2+I_{\mathrm{drif}}(t\wedge T_R)
            +I_{\mathrm{diff}}(t\wedge T_R).
\end{split}
\end{equation}

 For Hermitian matrices $A$ and $B,$ write $A\leq B$ if $B-A$ is positive semidefinite. 
By \eqref{eq:kernel} and \eqref{eq:symmetry-growth},
\begin{equation}\notag
\begin{split}
\frac1N\sum_{i,j=1}^{\ell}
\tr\!\bigl(\gamma_i(X_s)\beta_j(X_s)\bigr)\beta_i(X_s)\gamma_j(X_s)&=\int_{\mathbb R}k(X_s,u)k(u,X_s)\,\mu_s^{(N)}(\d u)\\
&\leq K(1+2\|X_s\|^2)I_N.
\end{split}
\end{equation} 
Together with $X_s\alpha(X_s)\leq c_\alpha(I_N+X_s^2)$ from
\eqref{eq:radial}, this gives
\begin{equation}\notag
\begin{split}
I_{\mathrm{drif}}(t\wedge T_R)
&\leq 2(c_\alpha+K)
\left[\int_0^{t\wedge T_R}(1+\|X_s\|^2)\d s\right]I_N\\
&\leq \frac{2(c_\alpha+K)R}{\lambda}
      \bigl(e^{\lambda(t\wedge T_R)}-1\bigr)I_N.
\end{split}
\end{equation}

For $\lambda\ge 8(c_\alpha+K),$ applying the largest eigenvalue to \eqref{eq:matrix-stopped-square} and using the preceding matrix-order bound gives
\begin{equation}\notag
\begin{split}
1+\|X_{t\wedge T_R}\|^2
&=\lambda_{\max}\!\left(I_N+X_{t\wedge T_R}^2\right)\\
&\le 1+B^2+\frac{2(c_\alpha+K)R}{\lambda}
\bigl(e^{\lambda(t\wedge T_R)}-1\bigr)
+\|I_{\mathrm{diff}}(t\wedge T_R)\|\\
&\le \frac R4e^{\lambda(t\wedge T_R)}
+\|I_{\mathrm{diff}}(t\wedge T_R)\|.
\end{split}
\end{equation}
Evaluating at $t=T$ on the event $\{0\le T_R\le T\}$ gives
$\|I_{\mathrm{diff}}(T_R)\|
\ge \frac{3R}{4} e^{\lambda T_R}.$

Divide $[0,T]$ into a partition $0=t_0\le t_1\le \ldots \le t_n$ with a constant step size $h=\frac{\log 2}{\lambda}.$ Here $n= \left\lceil\frac{\lambda T}{\log 2}\right\rceil$ and $t_n:=T.$ Fix $j\in\{0,\ldots,n-1\}.$ On the event $\{t_j\le T_R\le t_{j+1}\},$ we have
\begin{equation}\notag
\sup_{t_j\le t\le t_{j+1}}\|I_{\mathrm{diff}}(t\wedge T_R)\|
\ge \|I_{\mathrm{diff}}(T_R)\|
\ge \frac{3R}{4}e^{\lambda T_R}
\ge \frac{3R}{4}e^{\lambda t_j}
=:r_j,
\end{equation}
which means
\begin{equation}\label{eq:stopped-time-comparison}
\{t_j\le T_R\le t_{j+1}\}\subseteq
\left\{
\sup_{t_j\le t\le t_{j+1}}\|I_{\mathrm{diff}}(t\wedge T_R)\|
\ge r_j
\right\}.
\end{equation}

For a deterministic unit vector $\xi\in\C^N,$ let $\nu_{s,\xi}$ be the probability measure determined by $\int f\,\d \nu_{s,\xi}=\xi^*f(X_s)\xi.$ Writing $M_t^\xi=\xi^*I_{\mathrm{diff}}(t\wedge T_R)\xi,$ it then follows from \eqref{eq:covariance} and \eqref{eq:symmetry-growth} that
\begin{equation}\label{eq:matrix-uniform-scalar-bracket}
\begin{split}
\langle M^\xi \rangle_{t}
&=\int_0^{t\wedge T_R}\frac{1}{N} \|\sum_{i=1}^{\ell}(\gamma_i(X_s)\xi\xi^*X_s\beta_i(X_s)+\gamma_i(X_s)X_s\xi\xi^*\beta_i(X_s))\|_{\mathrm{HS}}^2 \d s\\
&=\int_0^{t\wedge T_R}\frac{1}{N} \iint_{\mathbb R^2}(u+v)^2 k(v,u)^2\,\nu_{s,\xi}(\d u)\nu_{s,\xi}(\d v) \d s\\
&\le \int_0^t \frac{\mathbf 1_{\{s\le T_R\}}}{N}8 K(1+\|X_s\|^2)^2\,\d s\\
&\le\frac{8KR^2}{N}\int_0^t e^{2\lambda s}\d s
\le \frac{4KR^2}{\lambda N}e^{2\lambda t}.
\end{split}
\end{equation}
 In particular, $M^\xi$ is a continuous square-integrable real
 martingale with $M_0^\xi=0.$ 
Suppose $K>0.$ For every constant $r\in(0,r_j),$ Proposition~\ref{prop:matrix-exp} with $M_j=\frac{4KR^2}{\lambda}e^{2\lambda t_{j+1}}$ therefore yields
\begin{equation}\notag
\begin{split}
\mathbb P\!\left(
\sup_{t_j\le t\le t_{j+1}}
\|I_{\mathrm{diff}}(t\wedge T_R)\|\ge r_j
\right)
&\le
\mathbb P\!\left(
\sup_{0\le t\le t_{j+1}}
\|I_{\mathrm{diff}}(t\wedge T_R)\|>r
\right)\\
&\le 2\exp\!\left(2N\log9-\frac{Nr^2}{8M_j}\right).
\end{split}
\end{equation}
Letting $r\uparrow r_j,$ we obtain
\begin{equation}\notag
\begin{split}
\P\!\left(\sup_{t_j\le t\le t_{j+1}} \|I_{\mathrm{diff}}(t\wedge T_R)\|
\ge r_j\right)
&\le 2\exp\!\left(2N\log9
-\frac{N (3R/4)^2 e^{2\lambda t_j}}
{8\,(4KR^2/\lambda)e^{2\lambda (t_j+h)}}\right)\\
&=2\exp\!\left[N\left(2\log9-\frac{9\lambda}{2048 K}\right)\right],
\end{split}
\end{equation}
where the last inequality used $h=\frac{\log 2}{\lambda}.$
Taking the union over $j,$ we obtain from \eqref{eq:stopped-time-comparison} that
\begin{equation}\notag
\P(0\le T_R\le T)
\le \exp\!\left[
N\left(2\log 9+\log(2n)-\frac{9\lambda}{2048 K}\right)
\right],
\end{equation}
where the last inequality uses $N\ge1.$
Since $\log(2\left\lceil\frac{\lambda T}{\log 2}\right\rceil)=o(\lambda)$ as $\lambda\to\infty,$ we can choose
$\lambda\ge 8(c_\alpha+K),$ independently of $N,$ such that
$\frac{9\lambda}{2048K}-\log(2\left\lceil\frac{\lambda T}{\log 2}\right\rceil)-2\log 9\ge c,$ for some $c>0.$
Thus $\P(0\le  T_R\le T)\le e^{-cN}.$ If $K=0,$ then $\|I_{\mathrm{diff}}(t\wedge T_R)\|=0$ for all $t\in[0,T]$ almost surely,  which yields $\P(0\le T_R\le T)=0.$

Let $B_T=(Re^{\lambda T}-1)^{1/2}.$ By continuity and the definition
of $T_R,$
\begin{equation}\notag
\P\!\left(\sup_{0\le t\le T}\|X_t^{(N)}\|\ge B_T\right)
\le \P(0\le T_R\le T)\le e^{-cN}.
\end{equation}
Therefore, Borel-Cantelli's lemma gives
$\sup_{N\ge1}\sup_{0\le t\le T}\|X_t^{(N)}\|<\infty$
almost surely for every finite $T.$
\end{proof}

%%%%%%%%%%%%%%%%%%%%%%%%%%%%%%%%%%%%%%%%%%%%
%%%%%%%%%%%%%%%%%%%%%%%%%%%%%%%%%%%%%%%%%%%%
\section{Weak convergence}\label{sec:weak}
Throughout this section we assume Assumptions~\ref{ass:A1}--\ref{ass:A3}. In the subsection~\ref{subsec:tightness}, we also assume Assumption~\ref{ass:I1}. The solution of matrix-valued SDE~\eqref{eq:matrix} is global by Theorem~\ref{thm:intro-matrix-global}. We first consider fixed $z\in\C^+$; the extension to all $z\in\C^+$ is established at the proof of Theorem~\ref{thm:intro-limit-equation}. For $\nu\in\mathcal P(\R),$ whenever the following integrals are absolutely convergent, write
\begin{equation}\notag
\begin{split}
F_z(\nu)&:=\int_\R\frac{\alpha(u)}{(z-u)^2}\nu(\d u),\\
H_z(\nu)&:=\iint_{\R^2}\frac{k(u,v)^2}{(z-u)^2(z-v)}\nu(\d u)\nu(\d v).
\end{split}
\end{equation}
\subsection{The equation of the Cauchy transform}
\label{subsec:martingale-convergence}

\begin{proof}[Proof of Proposition~\ref{prop:intro-resolvent}]
By Theorem~\ref{thm:intro-matrix-global}, $X^{(N)}$ is a global continuous Hermitian matrix-valued It\^o process. For any $z\in\C^+$ and $f(u)=(z-u)^{-1},$ we have $f\in C^2(\R;\C)$ and $\langle\mu_t^{(N)},f\rangle=G_z(\mu_t^{(N)}).$ Direct differentiation and \eqref{eq:divided} imply $f'(u)=\frac1{(z-u)^2}$ and $D_f(u,v)=\frac1{(z-u)^2(z-v)}+\frac1{(z-v)^2(z-u)}.$
By the traced functional matrix It\^o formula \eqref{eq:matrix-ito}, we have
\begin{equation}\notag
  \begin{split}
    \d G_z(\mu_t^{(N)})
&=\langle\mu_t^{(N)},\alpha f'\rangle\d t
+\frac12\iint_{\R^2} k(u,v)^2D_f(u,v)\mu_t^{(N)}(\d u)\mu_t^{(N)}(\d v)\d t
+\d M_{f,t}^{(N)}\\
&=F_z(\mu_t^{(N)})\d t
+H_z(\mu_t^{(N)})\d t
+\frac1N\tr\left(\kappa(X_t^{(N)})(zI_N-X_t^{(N)})^{-2}\d W_t^{(N)}\right),
  \end{split}
\end{equation}
 where we used the symmetry in \eqref{eq:symmetry-growth} to interchange $u$ and $v$ in the second term of $D_f.$
For any $t\ge 0,$ integrating over $[0,t]$ yields
\begin{equation}\label{eq:G}
G_z(\mu_t^{(N)})=G_z(\mu_0^{(N)})
+\int_0^t F_z(\mu_s^{(N)}) \d s+\int_0^t H_z(\mu_s^{(N)}) \d s
+M_t^{(N)}(z),
\end{equation}
where
\begin{equation}\notag
M_t^{(N)}(z)=\frac1N\tr\int_0^t\kappa(X_s^{(N)})(zI_N-X_s^{(N)})^{-2}\d W_s^{(N)}.
\end{equation}

For every $T<\infty$ and $0\le t\le T,$ the covariance identities in \eqref{eq:covariance} and the growth bound in \eqref{eq:symmetry-growth} yield
\begin{equation}\notag
\E|M_t^{(N)}(z)|^2
=\frac1{N^2}\E\int_0^t\int_\R\frac{\kappa(u)^2}{|z-u|^4}\mu_s^{(N)}(\d u)\d s
\le\frac{q_zt}{N^2},
\end{equation}
where $q_z:= K\sup_{u\in\R}\frac{1+2u^2}{|z-u|^4}<\infty.$ Hence $M^{(N)}(z)$ is a square-integrable martingale on $[0,T].$ Doob's inequality \cite[Theorem 9.17]{Kallenberg2021} then yields
\begin{equation}\label{eq:mart-L2}
\E\sup_{0\le t\le T}|M_t^{(N)}(z)|^2\le4\E|M_T^{(N)}(z)|^2\le\frac{4q_zT}{N^2}.
\end{equation}
For every $\varepsilon>0,$ Markov's inequality and \eqref{eq:mart-L2} imply
\begin{equation}\notag
\sum_{N=1}^\infty\P\left(\sup_{0\le t\le T}|M_t^{(N)}(z)|>\varepsilon\right) \le\frac{4q_zT}{\varepsilon^2}\sum_{N=1}^\infty N^{-2}<\infty.
\end{equation}
By the Borel-Cantelli lemma, we conclude that $\sup_{0\le t\le T}|M_t^{(N)}(z)|\to0$ almost surely, as $N\to\infty$.
\end{proof}

%%%%%%%%%%%%%%%%%%%%%%%%%%%%%%%%%%%%%%%%%%%%
\subsection{Tightness of the empirical measure processes}\label{subsec:tightness}

To prove tightness, we need to control the time increment of the Cauchy transform $G_z(\mu_\cdot^{(N)})$ which has the form \eqref{eq:G}. Assumption~\ref{ass:A3} does not ensure that $u\mapsto\alpha(u)/(z-u)^2$ is bounded, so we estimate $F_z$ using a bounded part $F_{z,R}$ and the cutoff error $F_z-F_{z,R}.$ More precisely, for each $R>0,$ choose and fix a smooth compactly supported function $\chi_R:\R\to[0,1]$ that equals $1$ on $[-R,R]$ and $0$ outside $[-2R,2R].$ For $z\in\C^+$ and $\nu\in\mathcal P(\R),$ define
\begin{equation}\label{eq:Azr}
F_{z,R}(\nu)=\int_{\R}\frac{\chi_R(u)\alpha(u)}{(z-u)^2}\nu(\d u).
\end{equation}
By Assumption~\ref{ass:A1}, $F_{z,R}$ is bounded and continuous on $\mathcal P(\R).$ To control the cutoff error $F_z-F_{z,R}$, we introduce the
continuous function
\begin{equation}\notag
\Phi_\alpha(u)=c_\alpha(1+u^2)-u\alpha(u)\ge0,
\end{equation}
where nonnegativity follows from Assumption~\ref{ass:A3}.
The following proposition provides a bound to control the cutoff error.
\begin{proposition}\label{prop:integrated-drift}
Suppose that Assumptions~\ref{ass:A1}--\ref{ass:A3} and Assumption~\ref{ass:I1} hold.
Then, for every $T<\infty,$ there is $C_T<\infty$ such that
\begin{equation}\label{eq:integrated-D}
\sup_N\E\int_0^T\langle \mu_s^{(N)}, \Phi_\alpha\rangle\d s\le C_T.
\end{equation}
Moreover, for every $z\in\C^+$ and every $R>2(1+|z|),$
\begin{equation}\label{eq:drift-tail}
\sup_N\E\int_0^T\int_{\{|u|>R\}}\frac{|\alpha(u)|}{|z-u|^2}\mu_s^{(N)}(\d u)\d s \le\frac{8c_\alpha T}{R}+\frac{4C_T}{R^3}.
\end{equation}
\end{proposition}
\begin{proof}
The traced functional matrix It\^o formula \eqref{eq:matrix-ito} applied to $f(u)=u^2$ shows
\begin{equation}\label{eq:trace-ito-x2}
\d  \langle\mu_t^{(N)},u^2\rangle=2\langle\mu_t^{(N)},u \alpha(u)\rangle\d t+\iint_{\R^2} k(u,v)^2\mu_t^{(N)}(\d u)\mu_t^{(N)}(\d v)\d t+\d M_{f,t}^{(N)}.
\end{equation}
For $R>0,$ set $T_R=\inf\{0\le t\le T:\|X^{(N)}_t\|\ge R\}.$ The integrand in $M_{f,t}^{(N)}$ is bounded before $T_R,$ so the martingale $M_{f,t\wedge T_R}^{(N)}$ has zero expectation. Therefore, integrating over $[0,t\wedge T_R]$ in the two side of \eqref{eq:trace-ito-x2}, and then taking expectations and substituting $u\alpha(u)=c_\alpha(1+u^2)-\Phi_\alpha(u),$ we have 
\begin{equation}\notag
\begin{split}
\E m_2(\mu_{t\wedge T_R}^{(N)})
&=\E m_2(\mu_{0}^{(N)})+2\E\int_0^{t\wedge T_R}\left(c_\alpha(1+m_2(\mu_s^{(N)}))-\langle \mu_s^{(N)}, \Phi_\alpha\rangle\right)\d s\\
&\quad+\E\int_0^{t\wedge T_R}\iint_{\R^2} k(u,v)^2\mu_s^{(N)}(\d u)\mu_s^{(N)}(\d v)\d s.
\end{split}
\end{equation}
Since $\E m_2(\mu_{t\wedge T_R}^{(N)})$ is nonnegative and the growth bound in \eqref{eq:symmetry-growth} implies
\begin{equation}\notag
\iint_{\R^2} k(u,v)^2\mu_s^{(N)}(\d u)\mu_s^{(N)}(\d v)\le K(1+2m_2(\mu_s^{(N)})),
\end{equation}
we obtain, for any $0\le t\le T,$
\begin{equation}\notag
\begin{split}
2\E\int_0^{t\wedge T_R}\langle \mu_s^{(N)}, \Phi_\alpha\rangle\d s &\le \E m_2(\mu_{0}^{(N)})+(2c_\alpha+2K)\int_0^T\bigl(1+\E m_2(\mu_s^{(N)})\bigr)\d s\\
&\le U_1+(2c_\alpha+2K)Te^{c_1T}(1+U_1),
\end{split}
\end{equation}
where the last inequality follows from  \eqref{eq:moment} with $p=1$ and Assumption~\ref{ass:I1}. Denote $C_T=\frac12\bigl[U_1+(2c_\alpha+2K)Te^{c_1T}(1+U_1)\bigr],$ which is independent of $N.$ By Theorem~\ref{thm:intro-matrix-global}, $T_R\uparrow\infty$ almost surely as $R\to\infty$. Then letting $R \to \infty$ and using the monotone convergence theorem (note that $\Phi_\alpha\ge0$), we obtain \eqref{eq:integrated-D}.

Fix a new $R>2(1+|z|).$ For $|u|>R,$ one has $|z-u|\ge|u|/2.$ It then follows from $|u\alpha(u)|\le c_\alpha(1+u^2)+\Phi_\alpha(u)$ that
\begin{equation}\label{eq:pointwise-drift-tail}
\frac{|\alpha(u)|}{|z-u|^2}\le\frac{4c_\alpha(1+u^2)}{|u|^3}+\frac{4\Phi_\alpha(u)}{|u|^3}\le\frac{8c_\alpha}{R}+\frac{4\Phi_\alpha(u)}{R^3}.
\end{equation}
Integrating \eqref{eq:pointwise-drift-tail} and using \eqref{eq:integrated-D} proves \eqref{eq:drift-tail}.
\end{proof}

Based on the above estimate \eqref{eq:drift-tail}, we can prove the equicontinuity of the Cauchy transforms in probability as follows.

\begin{proposition}\label{prop:equiconti-g}
Suppose that Assumptions~\ref{ass:A1}--\ref{ass:A3} and Assumption~\ref{ass:I1} hold. For every $T<\infty,$ $z\in\C^+,$ and $\varepsilon>0,$
\begin{equation}\notag
\lim_{\delta\downarrow0}\sup_N\P\left(\sup_{\substack{s,t\in[0,T]\\|t-s|\le\delta}}|G_z(\mu_t^{(N)})-G_z(\mu_s^{(N)})|>\varepsilon\right)=0.
\end{equation}
\end{proposition}
\begin{proof}
Fix $T<\infty$ and $z\in\C^+.$ For $0\le s<t\le T,$  it follows from \eqref{eq:G} that
\begin{equation}\label{eq:g}
G_z(\mu_t^{(N)})-G_z(\mu_s^{(N)})=\int_s^t F_z(\mu_r^{(N)})\d r+\int_s^t H_z(\mu_r^{(N)})\d r+M_t^{(N)}(z)-M_s^{(N)}(z).
\end{equation}
For $R>2(1+|z|),$ using \eqref{eq:Azr} and then letting $C_{\alpha,R,z}:=(\operatorname{Im}z)^{-2}\sup_{|u|\le2R}|\alpha(u)|<\infty,$ we obtain
\begin{equation}\label{eq:drift-moment-bound}
\left|\int_s^t F_z(\mu_r^{(N)})\d r\right|
\le C_{\alpha,R,z}(t-s)
+\int_0^T|F_z(\mu_r^{(N)})-F_{z,R}(\mu_r^{(N)})|\d r.
\end{equation}
The growth bound in \eqref{eq:symmetry-growth} and the Cauchy-Schwarz inequality yield a constant $C_{z,K}<\infty$ such that
\begin{equation}\label{eq:diffusion-moment-bound}
\begin{split}
\left|\int_s^t H_z(\mu_r^{(N)})\d r\right|
&\le\int_s^t\iint_{\R^2}\frac{k(u,v)^2}{|z-u|^2|z-v|}\,\mu_r^{(N)}(\d u)\mu_r^{(N)}(\d v)\d r\\
&\le \int_s^t \int_\R\, C_{z,K}(1+|v|)\,\mu_r^{(N)}(\d v)\d r\\
&\le C_{z,K}\int_s^t\bigl(1+\sqrt{m_2(\mu_r^{(N)})}\bigr)\d r.
\end{split}
\end{equation}
Indeed, for all $u,v\in\R,$
\begin{equation}\label{eq:diffusion-linear-growth}
\frac{k(u,v)^2}{|z-u|^2|z-v|}
\le K\left(\frac{1+u^2}{\operatorname{Im}z\,|z-u|^2}+\frac{v^2}{(\operatorname{Im}z)^2|z-v|}\right)
\le C_{z,K}(1+|v|),
\end{equation}
where we used the fact that $\sup_{u\in\R}(1+u^2)/|z-u|^2<\infty$ and $|v/(z-v)|\le1+|z|/\operatorname{Im}z.$ 
For fixed $A>0$ and $R>2(1+|z|),$ choose $\delta>0$ so that
$\left(C_{\alpha,R,z}+C_{z,K}(1+\sqrt A)\right)\delta\le\varepsilon/3.
$
For each $N,$ on the event
\begin{equation}\notag
\begin{split}
\{\sup_{0\le r\le T}m_2(\mu_r^{(N)})&\le A\}\cap
\{\int_0^T|F_z(\mu_r^{(N)})-F_{z,R}(\mu_r^{(N)})|\d r
\le\frac{\varepsilon}{3}\}\\
&\cap\{\sup_{\substack{s,t\in[0,T]\\|t-s|\le\delta}}
|M_t^{(N)}(z)-M_s^{(N)}(z)|
\le\frac{\varepsilon}{3}\},
\end{split}
\end{equation}
substituting \eqref{eq:drift-moment-bound} and \eqref{eq:diffusion-moment-bound} into \eqref{eq:g} implies
\begin{equation}\notag
\sup_{\substack{s,t\in[0,T]\\|t-s|\le\delta}}
|G_z(\mu_t^{(N)})-G_z(\mu_s^{(N)})|
\le
\left(C_{\alpha,R,z}+C_{z,K}(1+\sqrt A)\right)\delta
+\frac{2\varepsilon}{3}
\le\varepsilon.
\end{equation}
Hence, the estimate \eqref{eq:maximal-moment} with $p=1$ and Markov's inequality applied to \eqref{eq:drift-tail} imply
\begin{equation}\label{eq:g0}
\begin{split}
&\sup_N\P\left(
\sup_{\substack{s,t\in[0,T]\\|t-s|\le\delta}}
|G_z(\mu_t^{(N)})-G_z(\mu_s^{(N)})|
>\varepsilon
\right)\\
&\quad\le
\frac{e^{c_1T}(1+U_1)}{1+A}
+\frac3\varepsilon
\left(\frac{8c_\alpha T}{R}+\frac{4C_T}{R^3}\right)\\
&\qquad+
\sup_N\P\left(
\sup_{\substack{s,t\in[0,T]\\|t-s|\le\delta}}
|M_t^{(N)}(z)-M_s^{(N)}(z)|
>\varepsilon/3
\right).
\end{split}
\end{equation}

By Proposition~\ref{prop:intro-resolvent}, $\sup_{0\le r\le T}|M_r^{(N)}(z)|\to0$ almost surely, as $N\to\infty$.
Combining the uniform continuity of $M_\cdot^{(N)}(z)$ on $[0,T]$ for any given $N,$ we obtain
\begin{equation}\notag
\lim_{\delta\downarrow0}\sup_N\sup_{\substack{s,t\in[0,T]\\|t-s|\le\delta}}|M_t^{(N)}(z)-M_s^{(N)}(z)|=0\quad\text{almost surely}.
\end{equation}
Since almost-sure convergence implies convergence in probability,
for every $\varepsilon>0$,
\begin{equation}\notag
\begin{split}
&\sup_N
\P\left(
\sup_{\substack{s,t\in[0,T]\\|t-s|\le\delta}}
|M_t^{(N)}(z)-M_s^{(N)}(z)|
>\frac{\varepsilon}{3}
\right)\\
&\quad\le
\P\left(
\sup_N
\sup_{\substack{s,t\in[0,T]\\|t-s|\le\delta}}
|M_t^{(N)}(z)-M_s^{(N)}(z)|
>\frac{\varepsilon}{3}
\right)
\longrightarrow0
\qquad\text{as }\delta\downarrow0.
\end{split}
\end{equation}
Therefore, letting $\delta\downarrow0$ in \eqref{eq:g0} and then letting $R\to\infty$ and $A\to\infty$, we complete the proof.
\end{proof}

Now we can prove the tightness of the empirical measure processes by combining the uniform boundedness in probability
of their second moments, given by \eqref{eq:maximal-moment}
with $p=1$, with the equicontinuity in probability of their
Cauchy transforms.

\begin{proposition}\label{thm:tight}
Suppose that Assumptions~\ref{ass:A1}--\ref{ass:A3} and Assumption~\ref{ass:I1} hold. For every $T<\infty,$ the family of the empirical measure processes $\{\mu^{(N)}\}_{N\in\N}$ are tight in $C([0,T],\mathcal P(\R)).$
\end{proposition}
\begin{proof}
The eigenvalues of a Hermitian matrix depend continuously on the matrix, so the continuity of $X^{(N)}_\cdot$ implies $\mu^{(N)}\in C([0,T],\mathcal P(\R))$ almost surely, for any $N\in\N$. 
For any $A>0,$ we denote 
$K_A:=\{\nu\in\mathcal P(\R):m_2(\nu)\le A\},$
which is compact in the weak topology of $\mathcal P(\R)$ \cite[Lemma B.2]{SongYaoYuan}.
The estimate \eqref{eq:maximal-moment} with $p=1$ yields as $A\to\infty$
\begin{equation}\notag
\sup_N\P\bigl(\mu^{(N)}\notin C([0,T],K_A)\bigr)
=\sup_N\P\left(\sup_{0\le t\le T}m_2(\mu_t^{(N)})>A\right)
\le\frac{e^{c_1T}(1+U_1)}{1+A}\to 0.
\end{equation}

On the other hand, recall the definition of the metric $d_{\rm w}$ from \eqref{eq:metric} and define for any $\nu\in C([0,T],\mathcal P(\R))$ and $\delta>0,$
\begin{equation}\notag
\omega_{d_{\rm w}}(\nu,\delta)=\sup_{\substack{s,t\in[0,T]\\|t-s|\le\delta}}d_{\rm w}(\nu_t,\nu_s).
\end{equation}
Fix $\varepsilon>0.$ Choose $J_\varepsilon$ so large that $\sum_{j>J_\varepsilon}2^{-j}<\frac{\varepsilon}{2}.$ If $\omega_{d_{\rm w}}(\mu^{(N)},\delta)>\varepsilon,$ then there exists some $1\le j\le J_\varepsilon$ such that
\begin{equation}\notag
\sup_{\substack{s,t\in[0,T]\\ |t-s|\le\delta}} \left|G_{z_j}(\mu_t^{(N)})-G_{z_j}(\mu_s^{(N)})\right| > \frac{\varepsilon}{2}.
\end{equation}
Therefore, Proposition~\ref{prop:equiconti-g} yields as $\delta\downarrow0$
\begin{equation}\label{eq:w}
  \begin{split}
    \sup_N \P\left( \omega_{d_{\rm w}}(\mu^{(N)},\delta)>\varepsilon\right) 
    &\le
\sum_{j=1}^{J_\varepsilon} \sup_N \P\left( \sup_{\substack{s,t\in[0,T]\\ |t-s|\le\delta}} \left| G_{z_j}(\mu_t^{(N)})-G_{z_j}(\mu_s^{(N)}) \right| > \frac{\varepsilon}{2} \right)\\
&\to 0.
  \end{split}
\end{equation}

To conclude, fix $0<\eta<1.$ Choose $A$ so that $\sup_N\P\bigl(\mu^{(N)}\notin C([0,T],K_A)\bigr)<\eta/2.$ For each $m\ge1,$ \eqref{eq:w} permits a choice of $\delta_m\downarrow0$ such that
\begin{equation}\notag
\sup_N\P\bigl(\omega_{d_{\rm w}}(\mu^{(N)},\delta_m)>1/m\bigr)<\eta\,2^{-m-1}.
\end{equation}
The Arzel\`a-Ascoli theorem and the compactness of $K_A$ imply that
\begin{equation}\notag
\mathcal K:=\left\{\nu\in C([0,T],K_A):\omega_{d_{\rm w}}(\nu,\delta_m)\le1/m\text{ for every }m\ge1\right\}
\end{equation}
is compact in $C([0,T],\mathcal P(\R)).$ 
Then we conclude that
\begin{equation}\notag
\begin{split}
\sup_{N}\mathbb P(\mu^{(N)}\notin\mathcal K)
&\le
\sup_{N}
\mathbb P\bigl(\mu^{(N)}\notin C([0,T],K_A)\bigr)\\
&\quad+
\sum_{m=1}^{\infty}
\sup_{N}
\mathbb P\left(
\omega_{d_{\mathrm w}}(\mu^{(N)},\delta_m)>\frac1m
\right)\\
&\le
\frac{\eta}{2}
+\eta\sum_{m=1}^{\infty}2^{-m-1}
=\eta,
\end{split}
\end{equation}
which proves tightness. 
\end{proof}

Tightness ensures that every subsequence has a further
subsequence converging in distribution in
$C([0,T],\mathcal P(\R))$.
It remains to show that every such limit satisfies \eqref{eq:intro-limit-equation}.

\begin{proof}[Proof of Theorem~\ref{thm:intro-limit-equation}]
Tightness follows from Proposition~\ref{thm:tight}. Assume that the subsequence $\mu^{(N_j)}\Rightarrow\mu$ in $C([0,T],\mathcal P(\R)).$ Fix $q\ge1,$ set $z=z_q$ from \eqref{eq:metric}. Proposition~\ref{prop:intro-resolvent} and Slutsky's theorem imply $(\mu^{(N_j)},M^{(N_j)}(z))\Rightarrow(\mu,0).$
The Skorokhod representation theorem \cite[Theorem 5.31]{Kallenberg2021} provides copies on a common probability space such that
\begin{equation}\label{eq:d-M-converge-as}
  \sup_{0\le t\le T}d_{\rm w}(\mu_t^{(N_j)},\mu_t)
+\sup_{0\le t\le T}|M_t^{(N_j)}(z)|\longrightarrow0
\quad\text{almost surely}.
\end{equation}
Here, we retain the same notation for those copies.
By bounded truncation, as in \cite[Section 4.2]{MP2022},
the absolutely convergent time integrals
$\int_0^t F_z(\nu_s)\d s$ and $\int_0^t H_z(\nu_s)\d s$
are Borel measurable functions of the measure-valued process $\nu$.
Since the original pairs $(\mu^{(N_j)},M^{(N_j)}(z))$ satisfy
\eqref{eq:intro-resolvent-equation} with absolutely convergent
time integrals, the Skorokhod copies satisfy
the same equation almost surely at every rational time,
and hence at all $t\in[0,T]$ by continuity.
 The definition of the metric $d_{\rm w}$ from \eqref{eq:metric} implies
\begin{equation}\notag
\sup_{0\le t\le T}|G_z(\mu_t^{(N_j)})-G_z(\mu_t)|\longrightarrow0
\quad\text{almost surely}.
\end{equation}
It remains to pass to the limit in the two time integrals in \eqref{eq:intro-resolvent-equation}. For fixed $R>2(1+|z|),$ it follows from the triangle inequality and \eqref{eq:Azr} that
\begin{equation}\notag
\begin{split}
\sup_{0\le t\le T}&\left|\int_0^t[F_z(\mu_s^{(N_j)})-F_z(\mu_s)]\d s\right|\le\sup_{0\le t\le T}\left|\int_0^t[F_{z,R}(\mu_s^{(N_j)})-F_{z,R}(\mu_s)]\d s\right|\\
&\qquad\qquad+\int_0^T|F_z(\mu_s^{(N_j)})-F_{z,R}(\mu_s^{(N_j)})|\d s
+\int_0^T|F_z(\mu_s)-F_{z,R}(\mu_s)|\d s.
\end{split}
\end{equation}
Since $F_{z,R}$ is bounded and continuous, the dominated convergence theorem yields, almost surely, as $j\to\infty$
\begin{equation}\label{eq:AzR-converge}
  \sup_{0\le t\le T}\left|\int_0^t[F_{z,R}(\mu_s^{(N_j)})-F_{z,R}(\mu_s)]\d s\right|\le\int_0^T|F_{z,R}(\mu_s^{(N_j)})-F_{z,R}(\mu_s)|\d s\longrightarrow0.
\end{equation}
For every $\varepsilon>0,$  Markov's inequality and \eqref{eq:drift-tail} give
\begin{equation}\label{eq:cutoff-error-matrix}
\P\left(\int_0^T|F_z(\mu_s^{(N_j)})-F_{z,R}(\mu_s^{(N_j)})|\d s >\frac{\varepsilon}{3}\right)\le\frac3\varepsilon\left(\frac{8c_\alpha T}{R}+\frac{4C_T}{R^3}\right).
\end{equation}
To get the same estimate for $\mu,$ we consider, for $L>0,$ the map $\nu\mapsto\int_0^T\langle\nu_s,\Phi_\alpha\wedge L\rangle\d s,$ which is bounded and continuous on $C([0,T],\mathcal P(\R))$ by bounded convergence theorem. The bound \eqref{eq:integrated-D} therefore imply
\begin{equation}\notag
\E\int_0^T\langle\mu_s,\Phi_\alpha\wedge L\rangle\d s
=\lim_{j\to\infty}\E\int_0^T\langle\mu_s^{(N_j)},\Phi_\alpha\wedge L\rangle\d s
\le C_T.
\end{equation}
Monotone convergence theorem as $L\to\infty$ yields
\begin{equation}\label{eq:limit-integrated-drift}
  \E\int_0^T\langle\mu_s,\Phi_\alpha\rangle\d s\le C_T.
\end{equation}
Then \eqref{eq:pointwise-drift-tail} and \eqref{eq:limit-integrated-drift} give
\begin{equation}\label{eq:limit-drift-tail}
\E\int_0^T|F_z(\mu_s)-F_{z,R}(\mu_s)|\d s
\le \E\int_0^T\int_\R \left(\frac{8c_\alpha}{R}+\frac{4\Phi_\alpha(u)}{R^3}\right) \mu_s(\d u)\d s
\le\frac{8c_\alpha T}{R}+\frac{4C_T}{R^3}
\end{equation}
and $\mathbb E\int_0^T|F_z(\mu_s)|\,\d s<\infty.$
Markov's inequality applied to \eqref{eq:limit-drift-tail}, together with \eqref{eq:AzR-converge} and \eqref{eq:cutoff-error-matrix}, imply
\begin{equation}\notag
\limsup_{j\to\infty}\P\left( \sup_{0\le t\le T}\left|\int_0^t[F_z(\mu_s^{(N_j)})-F_z(\mu_s)]\d s\right|>\varepsilon\right)\le\frac6\varepsilon\left(\frac{8c_\alpha T}{R}+\frac{4C_T}{R^3}\right).
\end{equation}
Letting $R\to\infty$ proves
\begin{equation}\label{eq:drift-integral-convergence}
\sup_{0\le t\le T}\left|\int_0^t[F_z(\mu_s^{(N_j)})-F_z(\mu_s)]\d s\right|
\longrightarrow0\quad\text{in probability}.
\end{equation}

On the other hand, since $C([0,T],K_A)$ is closed for any $A>0$, Portmanteau's theorem and \eqref{eq:maximal-moment} with $p=1$ yield
\begin{equation}\label{eq:limit-moment-bound}
\P\left(\sup_{0\le s\le T}m_2(\mu_s)>A\right)
\le\liminf_{j\to\infty}\P\left(\sup_{0\le s\le T}m_2(\mu_s^{(N_j)})>A\right)
\le\frac{e^{c_1T}(1+U_1)}{1+A},
\end{equation}
which means $\sup_{0\le s\le T}m_2(\mu_s)<\infty$ almost surely.
Denote $h_z(u,v):=\frac{k(u,v)^2}{(z-u)^2(z-v)}.$ For $L>0,$ we consider the bounded and continuous function $h_{z,L}=\frac{Lh_z}{L\vee|h_z|}.$ For any $\nu\in K_A,$ \eqref{eq:diffusion-linear-growth} implies
\begin{equation}\label{eq:h-error}
  \begin{split}
\iint_{\mathbb R^2} |h_z-h_{z,L}|\,\d(\nu\otimes\nu)
&\le
\iint_{\mathbb R^2} |h_z|\,\mathbf1_{\{|h_z|>L\}}\,\d(\nu\otimes\nu)
\le \iint_{\mathbb R^2} \frac{|h_z|^2}{L}\,\d(\nu\otimes\nu)
\\
&\le \frac{2C_{z,K}^2(1+A)}{L}
\longrightarrow0, \quad \text{as }L\to\infty,
  \end{split}
\end{equation}
and $\int_0^T |H_z(\mu_s)|\d s< \infty$ almost surely.
 Hence, weak convergence of product measures and \eqref{eq:h-error} imply that $H_z$ is continuous on $K_A.$ By compactness of $K_A,$ for every $\varepsilon>0$ choose $\delta>0$ such that $T|H_z(\nu)-H_z(\widetilde\nu)|\le\varepsilon$ when $d_{\rm w}(\nu,\widetilde\nu)\le\delta.$ On the event
\begin{equation}\notag
\{\sup_{0\le s\le T}m_2(\mu_s^{(N_j)})\le A\}\cap
\{\sup_{0\le s\le T}m_2(\mu_s)\le A\}\cap
\{\sup_{0\le s\le T}d_{\rm w}(\mu_s^{(N_j)},\mu_s)\le\delta\},
\end{equation}
we have
\begin{equation}\notag
\sup_{0\le t\le T}\left|\int_0^t[H_z(\mu_s^{(N_j)})-H_z(\mu_s)]\d s\right|
\le \int_0^T\left|H_z(\mu_s^{(N_j)})-H_z(\mu_s)\right|\d s
\le \varepsilon.
\end{equation}
The estimate \eqref{eq:maximal-moment} with $p=1$ and \eqref{eq:limit-moment-bound} therefore imply
\begin{equation}\notag
\begin{split}
\P&\left(\sup_{0\le t\le T}\left|
\int_0^t[H_z(\mu_s^{(N_j)})-H_z(\mu_s)]\d s
\right|>\varepsilon\right)\\
&\qquad\qquad\le\frac{2e^{c_1T}(1+U_1)}{1+A}
+\P\left(\sup_{0\le s\le T}d_{\rm w}(\mu_s^{(N_j)},\mu_s)>\delta\right).
\end{split}
\end{equation}
Using \eqref{eq:d-M-converge-as} by letting $j\to\infty$ and then letting $A\to\infty$ prove
\begin{equation}\label{eq:B-convergence-prob}
\sup_{0\le t\le T}\left|\int_0^t[H_z(\mu_s^{(N_j)})-H_z(\mu_s)]\d s\right|
\longrightarrow0\quad\text{in probability}.
\end{equation}

By \eqref{eq:intro-resolvent-equation}, we have
\begin{equation}\notag
  \begin{split}
&G_z(\mu_t)-G_z(\mu_0)
-\int_0^tF_z(\mu_s)\,\d s-\int_0^tH_z(\mu_s)\,\d s\\
&\quad=G_z(\mu_t)-G_z(\mu_t^{(N_j)})+G_z(\mu_0^{(N_j)})-G_z(\mu_0)
+ M_t^{(N_j)}(z)\\
&\qquad+
\int_0^t
\left[F_z(\mu_s^{(N_j)})
      -F_z(\mu_s)\right]\,\d s+
\int_0^t
\left[H_z(\mu_s^{(N_j)})
      -H_z(\mu_s)\right]\,\d s,
 \end{split}
 \end{equation}
it follows from \eqref{eq:d-M-converge-as}, \eqref{eq:drift-integral-convergence}, and \eqref{eq:B-convergence-prob} that
\begin{equation}\label{eq:G-equation-in-prob}
  \sup_{0\le t\le T}
\left|
G_{z}(\mu_t)-G_{z}(\mu_0)
-\int_0^tF_z(\mu_s)\,\d s-\int_0^tH_z(\mu_s)\,\d s
\right|\to 0 \quad \text{in probability.}
\end{equation}
Since $F_z(\mu_s),H_z(\mu_s)$ are absolutely integrable almost surely, for any fixed $z=z_q,$
\begin{equation}\label{eq:resolvent-equation}
  G_z(\mu_t)=G_z(\mu_0)
+\int_0^t F_z(\mu_s)\d s+\int_0^t H_z(\mu_s)\d s
\end{equation} also holds almost surely for the original limit.

For each $q\ge1,$ let
\begin{equation}\notag
E_q=
\left\{
\sup_{0\le t\le T}
\left|
G_{z_q}(\mu_t)-G_{z_q}(\mu_0)
-\int_0^t F_{z_q}(\mu_s)\d s-\int_0^t H_{z_q}(\mu_s)\d s
\right|=0
\right\}.
\end{equation}
Denote
\begin{equation}\notag
\Omega_0=
\left\{\sup_{0\le s\le T}m_2(\mu_s)<\infty\right\}
\cap
\left\{\int_0^T\langle\mu_s,\Phi_\alpha\rangle\d s<\infty\right\}
\cap
\bigcap_{q\ge1}E_q.
\end{equation}
By \eqref{eq:limit-moment-bound},
\eqref{eq:limit-integrated-drift}, and \eqref{eq:resolvent-equation} for each $z=z_q,$
\begin{equation}\notag
\begin{split}
\P(\Omega_0^c)
&\le
\P\!\left(\sup_{0\le s\le T}m_2(\mu_s)=\infty\right)
+\P\!\left(\int_0^T\langle\mu_s,\Phi_\alpha\rangle\d s=\infty\right)
+\sum_{q\ge1}\P(E_q^c)\\
&=0.
\end{split}
\end{equation}
Thus $\P(\Omega_0)=1.$ For any $\tilde z\in\C^+,$ choose $z_{q_n}\to\tilde  z$ as $n\to\infty$ and a compact set $\mathcal Z\subset\C^+$ containing this sequence and its limit. By the continuity of $\alpha$, \eqref{eq:pointwise-drift-tail}, and \eqref{eq:diffusion-linear-growth}, there is $C_{\mathcal Z}<\infty$ such that for any $u,v\in\R$
\begin{equation}\notag
\sup_{\tilde  z\in\mathcal Z} \frac{|\alpha(u)|}{|\tilde  z-u|^2} \le C_{\mathcal Z}(1+\Phi_\alpha(u)) \quad \text{and}\quad \sup_{\tilde  z\in\mathcal Z} \frac{k(u,v)^2}{|\tilde  z-u|^2|\tilde  z-v|} \le C_{\mathcal Z}(1+|v|).
\end{equation}
On $\Omega_0,$ the dominated convergence theorem then yields as $n\to\infty$
\begin{equation}\notag
\int_0^T
\left(
|F_{z_{q_n}}(\mu_s)-F_{\tilde  z}(\mu_s)|
+
|H_{z_{q_n}}(\mu_s)-H_{\tilde  z}(\mu_s)|
\right)\d s
\longrightarrow0.
\end{equation}
Moreover, as $n\to\infty$
\begin{equation}\notag
\sup_{0\le t\le T}|G_{z_{q_n}}(\mu_t)-G_{\tilde  z}(\mu_t)|
\le
\frac{|z_{q_n}-\tilde  z|}
{\operatorname{Im}z_{q_n}\operatorname{Im}\tilde  z}
\longrightarrow0.
\end{equation}
Passing to the limit in \eqref{eq:resolvent-equation} at $z=z_{q_n},$ we thus complete the proof.
\end{proof}

\begin{proof}[Proof of Corollary~\ref{cor:intro-weak-convergence}]
By Theorem~\ref{thm:intro-free-global}, $x$ is continuous and bounded on $[0,T].$ Functional calculus therefore implies the spectral measure process $\mu_x=\{\mu_{x_t}\}_{0\le t\le T}$ belongs to $ C([0,T],\mathcal P(\R)).$ For $z\in\C^+,$ the traced functional free It\^o formula \eqref{eq:free-ito} applied to $f(u)=(z-u)^{-1},$ together with the same calculation in the proof of Proposition~\ref{prop:intro-resolvent}, shows that the spectral measure process $\mu_{x}$ satisfies \eqref{eq:intro-limit-equation}. Moreover, $\mu_{x}$ is deterministic.

From Theorem~\ref{thm:intro-limit-equation} and $\mu_0^{(N)}\to\mu_{x_0}$ in probability, every subsequence limit $\mu$ satisfies \eqref{eq:intro-limit-equation} and $\mu_0=\mu_{x_0}$ almost surely. The uniqueness of  \eqref{eq:intro-limit-equation} thus yields
$\mu=\mu_{x}$ almost surely, which implies
$\mu^{(N)}\Rightarrow\mu_{x}$ as $N\to\infty$
in $C([0,T],\mathcal P(\R)).$
Convergence in distribution to a deterministic element is equivalent to convergence in probability \cite[Lemma 5.7]{Kallenberg2021}; hence as $N\to\infty$
\begin{equation}\notag
\sup_{0\le t\le T}d_{\rm w}(\mu_t^{(N)},\mu_{x_t})\longrightarrow0\qquad\text{in probability}.
\end{equation}
\end{proof}

\begin{remark}\label{rem:measure-uniqueness}
The spectral measure of the solution of free SDE~\eqref{eq:free} satisfies \eqref{eq:intro-limit-equation}. However, a solution of \eqref{eq:intro-limit-equation}
may not be represented as the spectral measure process
of a solution to the free SDE~\eqref{eq:free}. Thus, the uniqueness assumed in that corollary does not follow directly from pathwise uniqueness of the free SDE.
\end{remark}

%%%%%%%%%%%%%%%%%%%%%%%%%%%%%%%%%%%%%%%%%%%%
%%%%%%%%%%%%%%%%%%%%%%%%%%%%%%%%%%%%%%%%%%%%
\section{Strong convergence}\label{sec:strong}

Under Assumptions~\ref{ass:A2}--\ref{ass:A4},  Theorems~\ref{thm:intro-free-global} and \ref{thm:intro-matrix-global} provide the global solutions for the matrix-valued SDE \eqref{eq:matrix} and the free SDE \eqref{eq:free}. We first introduce their Euler approximations.

\subsection{The Euler schemes and their strong convergence}

We introduce the following Euler schemes for the free SDE~\eqref{eq:free} and matrix-valued SDE~\eqref{eq:matrix}, see \cite{milstein2021stochastic,SW2023,wei_stochastic_2025}.  
\begin{definition}
Fix $T>0$ and $0<h\le1.$ Let $n=\lceil T/h\rceil$ and $t_j=jh$ for $0\le j\le n.$ Starting from $Y_0^{(N)}=X_0^{(N)}$ and $y_0=x_0,$ for $j=0,\ldots,n-1,$ we define the matrix-valued Euler scheme
\begin{equation}\label{eq:matrix-Euler}
Y_{j+1}^{(N)}=Y_j^{(N)}+h\alpha(Y_j^{(N)})+
\sum_{i=1}^{\ell}\beta_i(Y_j^{(N)})
(W_{t_{j+1}}^{(N)}-W_{t_j}^{(N)})\gamma_i(Y_j^{(N)})
\end{equation}
and the free Euler scheme
\begin{equation}\label{eq:free-Euler}
y_{j+1}=y_j+h\alpha(y_j)+
\sum_{i=1}^{\ell}\beta_i(y_j)
(w_{t_{j+1}}-w_{t_j})\gamma_i(y_j).
\end{equation}
\end{definition}
For any $t_j\le t<t_j+h,$ we define the piecewise-constant continuous-time extensions:
\begin{equation}\label{eq:Euler-step-extension}
Y_t^{(N,h)}:=Y_j^{(N)},\qquad y_t^{(h)}:=y_j,
\end{equation}
By \eqref{eq:diffusion-self-adjoint} and the reality of $\alpha,$ we obtain that $Y_t^{(N,h)}$ is self-adjoint for $t\in[0,T]$ and adapted at its grid time.

\begin{proposition}\label{prop:Euler-comparison}
Suppose that Assumption~\ref{ass:A1}, the symmetry in Assumption~\ref{ass:A2}, and Assumption~\ref{ass:I2} hold. Then as $N\to\infty,$
\begin{equation}\label{eq:Euler-comparison}
(Y_0^{(N)},\ldots,Y_n^{(N)})
\longrightarrow
(y_0,\ldots,y_n)
\end{equation}
almost surely strongly.
\end{proposition}

\begin{proof}
For $j=0,\ldots,n-1,$ denote
\begin{equation}\label{eq:GUE-semicircle}
G_{j+1}^{(N)}=\frac{W_{t_{j+1}}^{(N)}-W_{t_j}^{(N)}}{\sqrt h},
\qquad
g_{j+1}=\frac{w_{t_{j+1}}-w_{t_j}}{\sqrt h}.
\end{equation}
It is clear that $G_1^{(N)},\ldots,G_n^{(N)}$
are independent normalized GUE matrices and $g_1,\ldots,g_n$
are freely independent semicircular elements of variance one. Since the family $\{G_j^{(N)}\}_{j=1}^n$ is independent of $X_0^{(N)}$ and the family $\{g_j\}_{j=1}^n$ is free from $x_0,$
Assumption~\ref{ass:I2} and \cite[Theorem 1.6]{Male2012} imply the almost sure strong convergence
\begin{equation}\label{eq:male-strong-convergence}
(X_0^{(N)},G_1^{(N)},\ldots,G_{n}^{(N)})
\longrightarrow(x_0,g_1,\ldots,g_{n}).
\end{equation}
For $j=0,\ldots,n-1,$ substituting the normalized increments \eqref{eq:GUE-semicircle} into the matrix and free Euler methods \eqref{eq:matrix-Euler} and \eqref{eq:free-Euler} respectively, we obtain 
\begin{equation}\notag
\begin{split}
Y_{j+1}^{(N)}={}&Y_j^{(N)}+h\alpha(Y_j^{(N)})+
\sqrt{h}\sum_{i=1}^{\ell}\beta_i(Y_j^{(N)})
G_{j+1}^{(N)}\gamma_i(Y_j^{(N)}),\\
y_{j+1}={}&y_j+h\alpha(y_j)+
\sqrt{h}\sum_{i=1}^{\ell}\beta_i(y_j)
g_{j+1}\gamma_i(y_j).
\end{split}
\end{equation}

For $j=0,\ldots,n,$ denote
\begin{equation}\notag
\begin{split}
\mathbf Z_j^{(N)}
&=\bigl(G_1^{(N)},\ldots,G_n^{(N)},Y_0^{(N)},
         Y_1^{(N)},\ldots,Y_j^{(N)}\bigr),\\
\mathbf z_j
&=\bigl(g_1,\ldots,g_n,y_0,y_1,\ldots,y_j\bigr).
\end{split}
\end{equation}
We now prove by induction that $\mathbf Z_j^{(N)}\to \mathbf z_j$ strongly almost surely as $N\to\infty.$ From \eqref{eq:male-strong-convergence}, it holds for $j=0.$ We assume that $\mathbf Z_j^{(N)}\to \mathbf z_j$ strongly almost surely as $N\to\infty$ for some $0\le j<n$.
Note that strong convergence is preserved by addition, multiplication, and continuous functional calculus of a self-adjoint element (see \cite[proof of Lemma 4.5]{CDK2015}). Hence, we deduce that as $N\to\infty,$ 
\begin{equation}\notag
\begin{split}
&\bigl(\mathbf Z_j^{(N)},\alpha(Y_j^{(N)}),
         (\beta_i(Y_j^{(N)}),\gamma_i(Y_j^{(N)}))_{i=1}^{\ell}\bigr)\longrightarrow
\bigl(\mathbf z_j,\alpha(y_j),
         (\beta_i(y_j),\gamma_i(y_j))_{i=1}^{\ell}\bigr)
\end{split}
\end{equation}
and then
$\mathbf Z_{j+1}^{(N)}\longrightarrow \mathbf z_{j+1}$
almost surely strongly. We complete the proof.
\end{proof}

%%%%%%%%%%%%%%%%%%%%%%%%%%%%%%%%%%%%%%%%%%%%
\subsection{Euler approximation of the free SDE}
For fixed $R>0$ and each coefficient $f \in \{\alpha, \beta_i, \gamma_i, i=1,\ldots,\ell\},$ denote $M_{f,R}:=\sup_{|u|\le R}|f(u)|$ and use the constant $L_{f,R}$ from \eqref{eq:oplip}. The following proposition generalizes \cite[Theorem 5.1]{BianeSpeicher2001} and \cite[Theorem 6.4]{SW2023}.
\begin{proposition}\label{prop:free-Euler}
  
Suppose that Assumptions~\ref{ass:A2}--\ref{ass:A4} hold. Fix $T>0$ and $R>M_T,$ where $M_T=\sup_{0\le t\le T}\|x_t\|<\infty$ by Theorem~\ref{thm:intro-free-global}. There exists some finite constant $C_{\rm F}(R,T)$ and $h_*>0,$ such that for every $0<h\le h_*,$
\begin{equation}\label{eq:free-Euler-error}
\sup_{0\le t\le T}\|x_t-y_t^{(h)}\|\le C_{\rm F}(R,T)\sqrt h.
\end{equation}
\end{proposition}

\begin{proof}
  Let $T_R:=\inf\{0\le t_m\le T: \|y_m\|\ge R\}.$
  For any $t\in[0,T\wedge T_R],$ there exists $j\in\{0,\ldots,n\}$ such that $t_j\le t<t_j+h$ and
\begin{equation}\label{eq:free-global-error}
  \begin{split}
   x_t-y_t^{(h)}&=x_t-y_j=x_t-x_{t_j}+x_{t_j}-y_j\\
    &=\int_{t_j}^t\alpha(x_s)\d s
     +\sum_{i=1}^\ell\int_{t_j}^t\beta_i(x_s)\d w_s\,\gamma_i(x_s)+\int_{0}^{t_j}[\alpha(x_s)-\alpha(y_s^{(h)})]\d s \\
    &\quad+\sum_{i=1}^\ell\int_{0}^{t_j}\bigl[\beta_i(x_s)\d w_s\,\gamma_i(x_s)-\beta_i(y_s^{(h)})\d w_s\,\gamma_i(y_s^{(h)})\bigr].
  \end{split}
\end{equation}
Since $\|x_s\|\le M_T<R$ for $0\le s\le T,$ the free Burkholder-Gundy (BG) inequality \cite[Theorem 3.2.1]{BS1998} gives
\begin{equation}\label{eq:free-exact-grid-increment}
  \begin{split}
     \left\|x_t-x_{t_j}\right\|
     &\le M_{\alpha,R}h+2\sqrt{2}\,\sum_{i=1}^\ell(\int_{t_j}^t\|\beta_i(x_s)\|^2\,\|\gamma_i(x_s)\|^2ds)^{\frac 12}\\
     &\le (M_{\alpha,R}+2\sqrt{2}\,M_{\mathrm{diff},R})\sqrt h,
  \end{split}
\end{equation}
where $M_{\mathrm{diff},R}:=\sum_{i=1}^\ell M_{\beta_i,R}M_{\gamma_i,R}.$
Next, since $\|y_s^{(h)}\|< R$ for $0\le s< T\wedge T_R,$ the Cauchy-Schwarz inequality, the free BG inequality, and the local operator Lipschitz conditions \eqref{eq:oplip} yield
\begin{equation}\label{eq:free-local-error}
\begin{split}
  \|x_{t_j}-y_j\|^2&\le 2\left\|\int_{0}^{t_j}[\alpha(x_s)-\alpha(y_s^{(h)})]\d s\right\|^2\\
&\quad+2\left\|\sum_{i=1}^\ell\int_{0}^{t_j}
[\beta_i(x_s)\d w_s\,\gamma_i(x_s)-\beta_i(y_s^{(h)})\d w_s\,\gamma_i(y_s^{(h)})]\right\|^2\\
&\le 2T L_{\alpha,R}^2\int_0^{t_j}\|x_s-y_s^{(h)}\|^2\d s\\
&\quad+16\Bigg[\sum_{i=1}^\ell
\left(\int_0^{t_j}\|\beta_i(x_s)-\beta_i(y_s^{(h)})\|^2
                       \|\gamma_i(x_s)\|^2\d s\right)^{1/2}\\
&\qquad+\sum_{i=1}^\ell
\left(\int_0^{t_j}\|\beta_i(y_s^{(h)})\|^2
                       \|\gamma_i(x_s)-\gamma_i(y_s^{(h)})\|^2\d s\right)^{1/2}
\Bigg]^2\\
&\le
2(T L_{\alpha,R}^2+8L_{\mathrm{diff},R}^2)
\int_{0}^{t_j}\|x_s-y_s^{(h)}\|^2\d s,
\end{split}
\end{equation}
where $L_{\mathrm{diff},R}:=\sum_{i=1}^\ell
\bigl(L_{\beta_i,R}M_{\gamma_i,R}+M_{\beta_i,R}L_{\gamma_i,R}\bigr).$ Denote 
\begin{equation}\notag
E_k:=\sup_{t_k\le t<t_k+h,\ t\le T\wedge T_R}\|x_t-y_k\|^2
\end{equation}
 for each $k$ with $t_k\le T\wedge T_R.$ Then
\begin{equation}\notag
  \int_{0}^{t_j}\|x_s-y_s^{(h)}\|^2\d s=\sum_{k=0}^{j-1}\int_{t_k}^{t_{k+1}}\|x_s-y_k\|^2\d s\leq \sum_{k=0}^{j-1} E_k h.
\end{equation}
Substituting \eqref{eq:free-exact-grid-increment} and \eqref{eq:free-local-error} into \eqref{eq:free-global-error} and taking the supremum over such $t$ for the fixed $j,$ we obtain
\begin{equation}\label{eq:free-grid-recursion}
E_j\le 2(M_{\alpha,R}+2\sqrt{2}\,M_{\mathrm{diff},R})^2h+4(T L_{\alpha,R}^2+8L_{\mathrm{diff},R}^2)\sum_{k=0}^{j-1} E_k h.
\end{equation}
To simplify, denote $C_1=2(M_{\alpha,R}+2\sqrt{2}\,M_{\mathrm{diff},R})^2$ and $C_2=4(T L_{\alpha,R}^2+8L_{\mathrm{diff},R}^2).$ Discrete Gronwall's lemma yields $E_j\leq C_1h e^{C_2hj}\leq  C_1h e^{C_2T},$ which means that
\begin{equation}\label{eq:free-Euler-grid-error}
\sup_{t_j\le t<t_j+h,\ t\le T\wedge T_R}\|x_t-y_j\|
\le C_F(R,T) \sqrt h,
\end{equation}
 where $C_F(R,T):=\sqrt{C_1e^{C_2T}}.$

Suppose $T_R<\infty.$ By definition, $T_R=t_m\le T$ for some $m\in\{1,\ldots,n\}$ with $\|y_m\|\ge R.$ Since $t_m=T\wedge T_R,$ applying \eqref{eq:free-Euler-grid-error}  with $j=m$ and $t=t_m$ yields
\begin{equation}\notag
R\leq\|y_m\|\le \|x_{t_m}-y_m\|+\|x_{t_m}\|\le C_F(R,T)\sqrt h+M_T.
\end{equation}
Choose $h_*\le1$ so that $C_F(R,T)\sqrt{h_*}+M_T<R,$ a contradiction. Hence, $T_R=\infty$ which completes the proof.
\end{proof}

\subsection{Euler approximation of the matrix-valued SDE}

\begin{theorem}\label{thm:matrix-Euler}
Suppose that Assumptions~\ref{ass:A2}--\ref{ass:A4} and Assumption~\ref{ass:I2} hold. Fix $T>0$ and $R>\max\{B,B_T,M_T\},$ where $B$ and $B_T$ are the constants from Theorem~\ref{thm:matrix-uniform-bound} and $M_T=\sup_{0\le t\le T}\|x_t\|.$ There are constants $C_{\rm M}(R,T)<\infty$ and $h_*>0,$ independent of $N,$ such that for $0<h\le h_*,$
\begin{equation}\label{eq:matrix-Euler-error}
\limsup_{N\to\infty}\sup_{0\le t\le T}
\|X_t^{(N)}-Y_t^{(N,h)}\|
\le C_{\mathrm M}(R,T)\sqrt h
\qquad\text{almost surely}.
\end{equation}
Moreover, there exists a $\P$-null set $\mathcal N_*$ such that for every dyadic $h=2^{-k}\le h_*,$ this holds on $\Omega\setminus\mathcal N_*$.
\end{theorem}

\begin{proof}
By Proposition~\ref{prop:free-Euler}, choose $0<h_*\le1$ such that $\max_{0\le t\le T}\|y_t^{(h)}\|<R$ for $0<h\le h_*.$ Then Proposition~\ref{prop:Euler-comparison} gives for all sufficiently large $N$,
\begin{equation}
  \max_{0\le t\le T}\|Y^{(N,h)}_t\|
  \leq
  \max_{0\le t\le T}|\|Y^{(N,h)}_t\|-\|y_t^{(h)}\||+\max_{0\le t\le T}\|y_t^{(h)}\|
  < R
\end{equation}
 almost surely. 
Letting
\begin{equation}\notag
\Omega_N:=\left\{\sup_{0\le t\le T}\|X_t^{(N)}\|\le B_T,\ 
                       \max_{0\le t\le T}\|Y_t^{(N,h)}\|<R\right\},
\end{equation}
it therefore follows from Theorem~\ref{thm:matrix-uniform-bound} that $\P\!\left(\liminf_{N\to\infty}\Omega_N\right)=1.$ 

Fix such an $h$ and write $X=X^{(N)}$ and $Y=Y^{(N,h)}$ for each $N\in\N.$  
For any $t\in[0,T]$, let $j=\lfloor t/h\rfloor$.
Then $t_j\le t<t_j+h$ and $Y_t=Y_j^{(N)}$.
 The matrix-valued SDE \eqref{eq:matrix} and the matrix-valued Euler method \eqref{eq:matrix-Euler} give
\begin{equation}\label{eq:matrix-euler-decomposition}
\begin{split}
X_t-Y_t
={}&(X_t-X_{t_j})+(X_{t_j}-Y_j^{(N)})\\
={}&\int_{t_j}^t\alpha(X_s)\d s
+\sum_{i=1}^{\ell}\int_{t_j}^t
  \beta_i(X_s)\,\d W_s^{(N)}\,\gamma_i(X_s)\\
&+\int_0^{t_j}\bigl[\alpha(X_s)-\alpha(Y_s)\bigr]\d s\\
&+\sum_{i=1}^{\ell}\int_0^{t_j}\bigl[
  \beta_i(X_s)\,\d W_s^{(N)}\,\gamma_i(X_s)
  -\beta_i(Y_s)\,\d W_s^{(N)}\,\gamma_i(Y_s)\bigr].\\
\end{split}
\end{equation}

We first estimate the increments $X_t-X_{t_j}$ on $\Omega_N.$ Since $B_T<R$,
$\left\|\int_{t_j}^t\alpha(X_s)\d s\right\|
\le M_{\alpha,R}h.$
For every grid index with $0\le t_j\le T$, define 
\begin{equation}\notag
  I_{j,t}=\sum_{i=1}^{\ell}\int_{t_j}^t \beta_i(X_s)\,\d W_s^{(N)}\,\gamma_i(X_s).
\end{equation}
The covariance identities in \eqref{eq:covariance} give, for $t_j\le t\le(t_j+h)\wedge T,$
\begin{equation}\notag
  \begin{split}
\sup_{\|\xi\|=1}\langle \xi^*I_{j,\cdot}\xi\rangle_t
&\le \frac{1}{N} \sup_{\|\xi\|=1}\int_{t_j}^t \|\sum_{i=1}^{\ell}\gamma_i(X_s)\xi\xi^*\beta_i(X_s)\|^2_{\mathrm{HS}}\d s\\
&\le \frac{1}{N} \sup_{\|\xi\|=1}\int_{t_j}^t (\sum_{i=1}^{\ell}\|\gamma_i(X_s)\|\|\beta_i(X_s)\|)^2\|\xi\xi^*\|^2_{\mathrm{HS}}\d s\\
&
\le \frac{M_{\mathrm{diff},R}^2h}{N},
\end{split}
\end{equation}
where $M_{\mathrm{diff},R}=\sum_{i=1}^\ell M_{\beta_i,R}M_{\gamma_i,R}.$ 
If $M_{\mathrm{diff},R}>0,$ since $I_{j,t}$ is Hermitian  continuous local martingale, we can apply \eqref{eq:matrix-exp-integrated} to obtain
\begin{equation}\notag
\begin{split}
&\sum_{N\ge1}\P\!\left(\Omega_N\cap
\left\{\max_{0\le t_j\le T}\sup_{t_j\le t\le(t_j+h)\wedge T}
\|I_{j,t}\|>9M_{\mathrm{diff},R}\sqrt h\right\}\right)\\
&\qquad\le 2(n+1)\sum_{N\ge1}\exp\!\left[N\left(2\log9-\tfrac{81}{8}\right)\right]<\infty, \qquad n=\lceil T/h\rceil.
\end{split}
\end{equation}
On $\Omega_N,$ Borel-Cantelli's lemma thus gives, almost surely for all sufficiently large $N,$
\begin{equation}\label{eq:matrix-euler-increment-estimate}
\max_{0\le t_j\le T}\sup_{t_j\le t\le(t_j+h)\wedge T}
\|X_t-X_{t_j}\|\le (M_{\alpha,R}+9M_{\mathrm{diff},R})\sqrt h.
\end{equation}
If $M_{\mathrm{diff},R}=0,$ then $I_{j,t}=0$ on $\Omega_N$ almost surely, which means that \eqref{eq:matrix-euler-increment-estimate} still holds.

We then bound the term $X_{t_j}-Y_j^{(N)}$ on $\Omega_N.$ It follows from \eqref{eq:oplip} and the Cauchy--Schwarz inequality that
\begin{equation}\label{eq:bound-drift}
\left\|\int_0^{t_j}[\alpha(X_s)-\alpha(Y_s)]\d s\right\|^2
\le T L_{\alpha,R}^2\int_0^{t_j}\|X_s-Y_s\|^2\d s.
\end{equation}
Let 
\begin{equation}\notag
I_t=\sum_{i=1}^{\ell}\int_0^{t}\bigl[ \beta_i(X_s)\,\d W_s^{(N)}\,\gamma_i(X_s)-\beta_i(Y_s)\,\d W_s^{(N)}\,\gamma_i(Y_s)\bigr],
\end{equation} 
which is a continuous Hermitian local martingale.
 Then the covariance identities in \eqref{eq:covariance} and \eqref{eq:oplip} yield 
\begin{equation}\label{eq:quadratic-variation-I}
    \begin{split}
\sup_{\|\xi\|=1}\langle \xi^*I\xi\rangle_{t_j} 
&\leq \frac{1}{N}\sup_{\|\xi\|=1} \int_0^{t_j} \Big\|\sum_{i=1}^{\ell}\bigl[\beta_i(X_s)\xi\xi^*\gamma_i(X_s)
  -\beta_i(Y_s)\xi\xi^*\gamma_i(Y_s)\bigr]\Big\|^2_{\mathrm{HS}} \d s\\
&\le \frac{1}{N} \sup_{\|\xi\|=1}\int_0^{t_j} L_{\mathrm{diff},R}^2 \|X_s-Y_s\|^2 \|\xi\xi^*\|^2_{\mathrm{HS}} \d s \\
&\le \frac{L_{\mathrm{diff},R}^2}{N}\int_0^{t_j}\|X_s-Y_s\|^2\d s.
\end{split}
\end{equation}
Fix an arbitrary grid point $0\le t_j\le T$ and write
$A_{N,j}:=\int_0^{t_j}\|X_s-Y_s\|^2\d s.$
Suppose first that $L_{\mathrm{diff},R}>0.$ On $\Omega_N,$ we have $A_{N,j}\le4R^2T.$ For each fixed integer $0\le q\le\lfloor 4R^2T/h\rfloor,$ consider the event
\begin{equation}\notag
E_{N,j,q}=\Omega_N\cap\{qh\le A_{N,j}<(q+1)h\}
\cap\left\{\|I_{t_j}\|>9L_{\mathrm{diff},R}\sqrt{h+A_{N,j}}\right\}.
\end{equation}
On $E_{N,j,q},$ we have $(q+1)h\le h+A_{N,j}.$ Together with \eqref{eq:quadratic-variation-I}, this gives
\begin{equation}\notag
\|I_{t_j}\|>9L_{\mathrm{diff},R}\sqrt{(q+1)h},
\qquad
\sup_{\|\xi\|=1}\langle\xi^*I\xi\rangle_{t_j}
\le\frac{L_{\mathrm{diff},R}^2(q+1)h}{N}.
\end{equation}
With $M=L_{\mathrm{diff},R}^2(q+1)h$ and $r_0=9\sqrt M,$ \eqref{eq:matrix-exp-integrated} therefore gives
\begin{equation}\notag
\P(E_{N,j,q})\le 2\exp\!\left[N\left(2\log9-\frac{81}{8}\right)\right].
\end{equation}
The ranges $[qh,(q+1)h), 0\le q\le\lfloor 4R^2T/h\rfloor$ cover all possible values of $A_{N,j}$ on $\Omega_N.$ Summing over $q$ gives
\begin{equation}\notag
\P\!\left(\bigcup_{q=0}^{\lfloor4R^2T/h\rfloor}E_{N,j,q}\right)
\le 2\left(1+\left\lfloor\frac{4R^2T}{h}\right\rfloor\right)
\exp\!\left[N\left(2\log9-\frac{81}{8}\right)\right].
\end{equation}
 For fixed $h,$ this bound is summable in $N$ because $2\log9<81/8.$
 By Borel-Cantelli's lemma and $\P(\liminf_{N\to\infty}\Omega_N)=1,$ almost surely for all sufficiently large $N,$
\begin{equation}\label{eq:bound-diff-I}
\|I_{t_j}\|\le 9L_{\mathrm{diff},R}\sqrt{h+\int_0^{t_j}\|X_s-Y_s\|^2\d s}.
\end{equation}
If $L_{\mathrm{diff},R}=0,$ then $I_{t_j}=0$ on $\Omega_N$ almost surely. Hence, \eqref{eq:bound-diff-I} holds almost surely at all grid points $0\le t_j\le T$ simultaneously for all sufficiently large $N.$ It therefore follows from \eqref{eq:bound-drift} and \eqref{eq:bound-diff-I} that
\begin{equation}\label{eq:matrix-euler-grid-estimate}
\|X_{t_j}-Y_j^{(N)}\|^2\le 162L_{\mathrm{diff},R}^2h
 +(2T L_{\alpha,R}^2+162L_{\mathrm{diff},R}^2)\int_0^{t_j}\|X_s-Y_s\|^2\d s.
\end{equation}

To conclude, on $\Omega_N,$ combining \eqref{eq:matrix-euler-increment-estimate} and \eqref{eq:matrix-euler-grid-estimate} gives, for any $0\le t\le T$
\begin{equation}\notag
\|X_t-Y_t\|^2
\le 2\|X_t-X_{t_j}\|^2+2\|X_{t_j}-Y_j^{(N)}\|^2\le C_{R,T}\left(h+\int_0^t\|X_s-Y_s\|^2\d s\right).
\end{equation}
Here $C_{R,T}$ is independent of $N$ and $h.$ Gronwall's inequality yields
$\sup_{0\le t\le T}\|X_t-Y_t\|^2\le C_{R,T}h e^{C_{R,T}T}$ almost surely for all sufficiently large $N.$ Taking the limit superior in $N$ proves, for fixed $0< h\le h_*,$ \eqref{eq:matrix-Euler-error} holds.

Choose $k_0\in\N$ such that $2^{-k_0}\le h_*$.
For each $k\ge k_0$, the preceding argument provides a
$\P$-null set $\mathcal N_k$ such that
\begin{equation}\label{eq:matrix-euler-convergence-w}
\sup_{0\le t\le T}
\|X_t^{(N)}(\omega)-Y_t^{(N,2^{-k})}(\omega)\|
\le C_{\mathrm M}(R,T)2^{-k/2}
\end{equation}
for every $\omega\in\Omega\setminus\mathcal N_k$
and all sufficiently large $N$.
Let $\mathcal N_*:=\bigcup_{k\ge k_0}\mathcal N_k.$
Then
$\P(\mathcal N_*)
\le\sum_{k\ge k_0}\P(\mathcal N_k)=0.$
Hence, for every $\omega\in\Omega\setminus\mathcal N_*$
and every $k\ge k_0$, 
\begin{equation}\notag
\limsup_{N\to\infty}
\sup_{0\le t\le T}
\|X_t^{(N)}(\omega)-Y_t^{(N,2^{-k})}(\omega)\|
\le C_{\mathrm M}(R,T)2^{-k/2}.
\end{equation}
\end{proof}

%%%%%%%%%%%%%%%%%%%%%%%%%%%%%%%%%%%%%%%%%%%%
\subsection{Strong convergence uniformly in time}\label{subsec:strong-convergence}

\begin{proof}[Proof of Theorem~\ref{thm:intro-strong}]
  Fix $T<\infty$ and choose
$R>\max\{B,B_T,M_T\}.$
By Proposition~\ref{prop:free-Euler} and Theorems~\ref{thm:intro-free-global}, \ref{thm:matrix-uniform-bound},and \ref{thm:matrix-Euler}, there exists $h_*>0$ such that for every dyadic $h=2^{-k}\le h_*,$ almost surely,
\begin{equation}\notag
\sup_{0\le t\le T}
\max\bigl\{
\|X_t^{(N)}\|,\ \|Y_t^{(N,h)}\|,\ \|x_t\|,\ \|y_t^{(h)}\|
\bigr\}\le R
\end{equation}
for all sufficiently large $N.$
Fix $m\ge1.$ For any $\mathbf t=(t_1,\ldots,t_m)\in[0,T]^m$ and noncommutative polynomial $P,$ we denote
\begin{equation}\notag
\begin{split}
\Delta_{N,h}(P):=
\sup_{\mathbf t\in[0,T]^m}\max\Bigl\{
&\bigl|N^{-1}\operatorname{tr}P(Y_{\mathbf t}^{(N,h)})
             -\tau P(y_{\mathbf t}^{(h)})\bigr|,\\
&\bigl|\|P(Y_{\mathbf t}^{(N,h)})\|
             -\|P(y_{\mathbf t}^{(h)})\|\bigr|
\Bigr\}.
\end{split}
\end{equation}
Proposition~\ref{prop:Euler-comparison} implies for fixed $ h=2^{-k}\le h_*,$
$\Delta_{N,h}(P)\to 0$ almost surely as $N\to\infty.$

Assume that $P=\sum_w c_w w$ where $w$ is a word with the form $w=Z_{j_1}\cdots Z_{j_d}$ of length $|w|=d\ge1$ and $j_1,\ldots,j_d\in\{1,\ldots,m\}$.
Letting $\mathbf A=(A_1,\ldots,A_m)$ and
$\mathbf B=(B_1,\ldots,B_m)$ be self-adjoint $m$-tuples
in the same algebra, with $\|A_r\|,\|B_r\|\le R$
for $1\le r\le m,$ we have
\begin{equation}\notag
  \begin{split}
    \|w(\mathbf A)-w(\mathbf B)\|
    &=\|\sum_{k=1}^{d} A_{j_1}\cdots A_{j_{k-1}} (A_{j_k}-B_{j_k}) B_{j_{k+1}}\cdots B_{j_d}\|\\
    &\le dR^{d-1}\max_{1\le r\le m}\|A_r-B_r\|,
  \end{split}
\end{equation}
and therefore
\begin{equation}\label{eq:polynomial-Lip}
\begin{split}
\|P(\mathbf A)-P(\mathbf B)\|
&\le
\sum_{|w|\ge1}|c_w|\,
\|w(\mathbf A)-w(\mathbf B)\|\\
&\le
L_{P,R}\max_{1\le r\le m}\|A_r-B_r\|,
\end{split}
\end{equation}
where $L_{P,R}:=\sum_{|w|\ge1}|c_w|\,|w|R^{|w|-1}$.
We refer to \cite[proof of Corollary~2.4]{Guionnet:2014aa} for a similar estimate.
Using \eqref{eq:polynomial-Lip} and the triangle inequality, we obtain
\begin{equation}\notag
\begin{split}
&\sup_{\mathbf t\in[0,T]^m}\max\Bigl\{
\bigl|N^{-1}\operatorname{tr}P(X_{\mathbf t}^{(N)})
                  -\tau P(x_{\mathbf t})\bigr|,\,
\bigl|\|P(X_{\mathbf t}^{(N)})\|
                  -\|P(x_{\mathbf t})\|\bigr|
\Bigr\}\\
&\qquad\le
\Delta_{N,h}(P)
+L_{P,R}\left(
\sup_{0\le t\le T}\|X_t^{(N)}-Y_t^{(N,h)}\|
+\sup_{0\le t\le T}\|x_t-y_t^{(h)}\|
\right).
\end{split}
\end{equation}
Taking the limit superior in $N,$ Proposition~\ref{prop:free-Euler} and Theorem~\ref{thm:matrix-Euler} yield there exists a $\P$-null set $\mathcal N_*$ such that
for every $\omega\in\Omega\setminus\mathcal N_*$,
\begin{equation}\label{eq:strong-convergence}
\begin{split}
&\limsup_{N\to\infty}
\sup_{\mathbf t\in[0,T]^m}
\max\Bigl\{
\bigl|
N^{-1}\operatorname{tr}P(X_{\mathbf t}^{(N)}(\omega))
-\tau P(x_{\mathbf t})
\bigr|,\,
\bigl|
\|P(X_{\mathbf t}^{(N)}(\omega))\|
-\|P(x_{\mathbf t})\|
\bigr|
\Bigr\}\\
&\qquad\le
L_{P,R}
\bigl[C_{\mathrm M}(R,T)+C_{\mathrm F}(R,T)\bigr]
2^{-k/2}.
\end{split}
\end{equation}
Since the left-hand side of \eqref{eq:strong-convergence}
is nonnegative and independent of $k$, letting $k\to\infty$
proves the strong convergence for every
$\omega\in\Omega\setminus\mathcal N_*$.
Finally, a countable intersection over time intervals $[0,L]$
with $L\in\N$ and dyadic step sizes yields the desired common
event of probability one.
\end{proof}

\begin{proof}[Proof of Corollary~\ref{cor:intro-strong-weak}]
Fix $T<\infty$ and work on the probability-one event from Theorems~\ref{thm:intro-strong} and \ref{thm:matrix-uniform-bound}. The uniform norm bounds give a finite $R$ such that, for all sufficiently large $N$ and every $0\le t\le T,$
\begin{equation}\notag
\operatorname{spec}(X_t^{(N)})\cup\operatorname{spec}(x_t)\subset[-R,R].
\end{equation}
For $j\ge1,$ let $r_j(u)=(z_j-u)^{-1},$ where $\{z_j\}$ is the dense subset used in \eqref{eq:metric}. For fixed $j$ and $\varepsilon>0,$ by the Weierstrass approximation theorem, there is a complex polynomial $P$ satisfying $\sup_{|u|\le R}|r_j(u)-P(u)|<\varepsilon.$
Then, by \eqref{eq:strong-trace}, as $N\to\infty,$
\begin{equation}\notag
\begin{split}
\sup_{0\le t\le T}
\left|\langle \mu_t^{(N)}, r_j\rangle-\langle \mu_{x_t}, r_j\rangle\right|
&\le2\varepsilon
+\sup_{0\le t\le T}
\left|\frac{1}{N}\tr P(X_t^{(N)})-\tau(P(x_t))\right|\to2\varepsilon.
\end{split}
\end{equation}
Letting $\varepsilon\downarrow0$ proves
$\sup_{0\le t\le T}|G_{z_j}(\mu_t^{(N)})-G_{z_j}(\mu_{x_t})|\to 0$ as $N\to\infty$
for every fixed $j.$ Given $J_0\ge1,$ the definition of the metric $d_{\rm w}$ \eqref{eq:metric} yields
\begin{equation}\notag
\sup_{0\le t\le T}d_{\rm w}(\mu_t^{(N)},\mu_{x_t}) \le\sum_{j=1}^{J_0}2^{-j} \left( \sup_{0\le t\le T}|G_{z_j}(\mu_t^{(N)})-G_{z_j}(\mu_{x_t})|\wedge1 \right) +\sum_{j>J_0}2^{-j}.
\end{equation}
For fixed $J_0,$ the finite sum tends to zero as $N\to\infty.$ Letting $J_0\to\infty$ proves the asserted convergence in $d_{\rm w}$ as $N\to\infty,$ uniformly on $[0,T].$
\end{proof}

%%%%%%%%%%%%%%%%%%%%%%%%%%%%%%%%%%%%%%%%%%%%
{\bf Acknowledgment.} 
We thank Profs. Guillaume Cébron, Xiangdong Li, Sijie Luo, and Roland Speicher for valuable discussions. We are partially supported by NSFC No. 12571147.
AI tools were used to assist with aside computations and references. All mathematical
arguments in this manuscript were verified and written by the authors.

\bigskip
\bibliographystyle{acm}
\bibliography{ref}

\end{document}